%% file: Hermite.tex
\documentclass[twoside]{article}[11pt]

\usepackage{amssymb,amsmath}
\usepackage{amsthm}
\usepackage[colorlinks,linkcolor=violet,citecolor=violet]{hyperref}
\usepackage[nameinlink]{cleveref}
\usepackage{float}
\usepackage{fullpage}
\usepackage[dvipsnames]{xcolor}
\usepackage{fancyhdr,datetime}
\usepackage{graphicx}
\usepackage{subcaption}
\usepackage{tikz,pgf,tikz-3dplot}
\usepackage{tikz-cd}
\usepackage{rotating}
\usepackage{etoolbox}
\usepackage{mathrsfs}
\usepackage[percent]{overpic}
\usepackage[export]{adjustbox}
\usepackage{stmaryrd}

\renewcommand\footnoterule{\kern-3pt \hrule width \textwidth \kern 2.6pt}

\input{macro22}

\title{The spectral bound is sharp for the chromatic number of $E_8$}

\author{Tobias Metzlaff\thanks{Beijing Institute of Mathematical Sciences and Applications}}

\newcommand{\Addresses}{{
		\bigskip
		\footnotesize
		
		T.~Metzlaff, \textsc{Beijing Institute of Mathematical Sciences and Applications, Beijing 101408, China}\par\nopagebreak
		\textit{E-mail address}: \texttt{tobias.metzlaff@bimsa.cn}\par\nopagebreak
		\textit{ORCID}: \texttt{0000-0002-0688-7074}
		
}}

\begin{document}

\maketitle\thispagestyle{empty}

\begin{abstract}
The Weyl group of a crystallographic root system has a multiplicative action on the compact torus. 
The orbit space of this action is a compact basic semi-algebraic set. 
We extend the unified and explicit polynomial description in terms of Hermite quadratic forms to the Weyl groups associated to root systems of type $F_4$, $E_6$, $E_7$, and $E_8$. 
This enables a proof for sharpness of the spectral bound for the chromatic number of the $E_8$ lattice. 
~
\end{abstract}

\tableofcontents

\input{section1_introduction_redraft}

\input{section2_ImageOfCosine}

\input{section3_symmetricpolynomialsandroots}

%\input{section7_D}

%\part*{Main results}

\input{section_F}

\input{section_E6}

\input{section_E7}

\input{section_E8}

\input{section9_MainProof}

\input{section9_voronoi}

\section*{Acknowledgments}

The author gratefully acknowledges funding from the Beijing Institute of Mathematical Sciences and Applications, 
is thankful for the discussions with Christine Bachoc (Bordeaux), Evelyne Hubert (Sophia Antipolis), Philippe Moustrou (Toulouse) and Cordian Riener (Trom\o) following up on \cite{torbits24,chromatic22}, 
and acknowledges the insights that Gabriele Nebe (Aachen) shared on root systems and in particular on $\RootF[4]$ after his doctoral defense at Inria M\'editerran\'ee.

%\section*{Statements and Declarations}

%The authors declare that they have no conflict of interest.

%All graphics were generated with Maple 2021 (Maplesoft, a division of Waterloo Maple Inc.).

%\bibliographystyle{acm}
\bibliographystyle{alpha}
{\bibliography{mybib.bib}}

\vspace*{\fill}

\Addresses

\end{document}

%% file: macro22.tex
\let\oldsection\section % Equations
\renewcommand{\section}{
  \renewcommand{\theequation}{\thesection.\arabic{equation}}
  \oldsection}

\newcommand{\mexp}[1]{\ensuremath{\exp(-2\pi \mathrm{i}\,\sprod{ #1 })}}
\newcommand{\N}{\mathbb{N}}

\newcommand\Z{\mathbb{Z}}
\newcommand\C{\mathbb{C}}
\newcommand\Q{\mathbb{Q}}
\newcommand\R{\mathbb{R}}

\newcommand{\Rt}{\ensuremath{\R[x]}}

\newcommand{\QX}{\ensuremath{\Q[z]}}

\newcommand{\Cx}{\ensuremath{\C[x^{\pm}]}}
\newcommand{\nops}[1]{\ensuremath{\vert #1  \vert}}

\newcommand{\trace}{\ensuremath{\mathrm{Tr}}} %Trace
\newcommand{\tbox}[1]{\ensuremath{\quad \mbox{#1} \quad}} % spaced text in mathmode

\newcommand{\GLZ}[1][n]{\ensuremath{\mathrm{GL}_{#1}(\Z)}}

\newcommand{\gva}{\ensuremath{\mathcal{W}}}
\newcommand{\RootA}[1][n-1]{\ensuremath{\mathrm{A}_{#1}}}
\newcommand{\RootB}[1][n]{\ensuremath{\mathrm{B}_{#1}}}
\newcommand{\RootC}[1][n]{\ensuremath{\mathrm{C}_{#1}}}
\newcommand{\RootD}[1][n]{\ensuremath{\mathrm{D}_{#1}}}
\newcommand{\RootE}[1][n]{\ensuremath{\mathrm{E}_{#1}}}
\newcommand{\RootF}[1][n]{\ensuremath{\mathrm{F}_{#1}}}
\newcommand{\RootG}[1][n]{\ensuremath{\mathrm{G}_{#1}}}

\newcommand{\weyl}{\ensuremath{\mathcal{W}}} %Weyl group

\newcommand{\roots}{\ensuremath{\rho}}
\newcommand{\Roots}{\ensuremath{\mathrm{R}}}
\newcommand{\Base}{\ensuremath{\mathrm{B}}}
\newcommand{\Corootlattice}{\ensuremath{\Lambda}}
\newcommand{\sprod}[1]{\ensuremath{\langle#1\rangle}} % scalar product

\newcommand{\fweight}[1]{\ensuremath{\omega_{#1}}}	%fundamental weights
\newcommand{\weight}{\ensuremath{\mu}} %any other weight
\newcommand{\Weights}{\Omega} %weightlattice

\newcommand{\orb}[1]{\ensuremath{{\theta}_{#1}}} % orbit polynomial
\newcommand{\bigorb}[1]{\ensuremath{{\Theta}_{#1}}} % big orbit polynomial
\newcommand{\rorb}[1]{\ensuremath{{\widehat{\theta}}_{#1}}} % orbit polynomial
\newcommand{\TT}{\ensuremath{\conj{T}}} %first kind real
\newcommand{\conj}[1]{\ensuremath{\widehat{#1}}}

\newcommand{\TTorus}{\mathbb{T}}		%Torus or complex unit circle
\newcommand{\bigcos}{\ensuremath{\vartheta}} %Hilbert map
\newcommand{\rbigcos}{\ensuremath{\widehat{\vartheta}}} %Hilbert map
\newcommand{\Image}{\ensuremath{\mathcal{T}}} %image of Hilbert map %\mathcal{T}
\newcommand{\rImage}{\ensuremath{\widehat{\mathcal{T}}}} %image of Hilbert map %\mathcal{T}

\def\row#1/#2!{#1_{\IfStrEq{#2}{}{n-1}{#2}} & \dynkin{#1}{#2}\\}

\newtheorem{lemma}{Lemma}[section]
\newtheorem{example}[lemma]{Example}

\newtheorem{definition}[lemma]{Definition}
\newtheorem{proposition}[lemma]{Proposition}
\newtheorem{remark}[lemma]{Remark}
\newtheorem{theorem}[lemma]{Theorem}

\newtheorem{corollary}[lemma]{Corollary}

{\scshape}{\slshape}

\newcommand{\italgf}{\slshape  }

%% file: section1_introduction_redraft.tex
% !TEX root = Hermite.tex

\section{Introduction}
\label{section_introduction}
\setcounter{equation}{0}

Subgroups of $\GLZ$ define multiplicative 
actions on the algebraic torus $(\C^*)^n$ 
that leave the compact torus 
$\TTorus^n:=\{(x_1,\ldots, x_n)\in \C^n \,\vert\, \forall\, 1\leq i \leq n:\,\nops{x_i} =1 \}$
invariant \cite{lorenz06}.
Of special significance among these groups 
are the integral representations of Weyl groups. 
For the Weyl group $\weyl$ associated to 
an irreducible crystallographic root system 
of type $\RootA$, $\RootC$, $\RootB$, $\RootD$, or $\RootG[2]$, 
\cite{torbits24} gives a unified and explicit polynomial description in 
terms of Hermite quadratic forms and generalized Chebyshev polynomials. 
In the present article, 
this work is extended to 
$\RootF[4]$, $\RootE[6]$, $\RootE[7]$, and $\RootE[8]$. 

The characterization in \cite{torbits24} was based on the observation 
\[
	\sigma_i\left(\frac{y_1+y_1^{-1}}{2},\ldots,\frac{y_m+y_m^{-1}}{2}\right)
\in	\Cx^\weyl .
\]
Here, $\sigma_i$ are the elementary symmetric polynomials and $\Cx^\weyl$ 
is the invariant ring of the multiplicative Weyl group action. 
This gives algebraic relations for the fundamental invariants, 
whose image is the orbit space. 
In particular, the orbit space is determined 
by solutions of symmetric polynomial systems being contained in a torus, 
which is equivalent to positivity of a Hermite quadratic form. 

The monomials $y_1,\ldots,y_m$ are obtained from the orbit of a fundamental weight.
In \cite{torbits24}, the first fundamental weight suffices in every type considered there.
For $\RootF[4]$, we use the orbit of the fourth fundamental weight, which consists of the short roots.
For $\RootE[6]$ and $\RootE[7]$, we use the orbits of minuscule weights, and for $\RootE[8]$ we use the orbit of the highest root.
\Cref{tab_OrbitParameters} gives the choice $\fweight{d}$ and the size $m$ of the Hermite matrix for each type.
In the classical type labels, $n$ denotes the ambient dimension of the root system.
For $\RootA$, we take all the monomials in the orbit. For the other types, we take one monomial from each opposite pair in the union of the orbit and its negative.

\begin{table}[ht]
\centering
\begin{tabular}{c|cccc}
	$\Roots$ & Rank $r$ & Weight $\fweight{d}$ & $\nops{\weyl\,\fweight{d}}$ & Matrix size $m$\\ \hline
	$\RootA$ & $n-1$ & $\fweight{1}$ & $n$ & $n$\\
	$\RootB[n],\,\RootC[n],\,\RootD[n]$ & $n$ & $\fweight{1}$ & $2n$ & $n$\\
	$\RootG[2]$ & $2$ & $\fweight{1}$ & $6$ & $3$\\
	$\RootF[4]$ & $4$ & $\fweight{4}$ & $24$ & $12$\\
	$\RootE[6]$ & $6$ & $\fweight{1}$ & $27$ & $27$\\
	$\RootE[7]$ & $7$ & $\fweight{7}$ & $56$ & $28$\\
	$\RootE[8]$ & $8$ & $\fweight{8}$ & $240$ & $120$
\end{tabular}
\caption{The weight orbits and the corresponding sizes of the Hermite matrices in the numbering of \cite{bourbaki456}.}
\label{tab_OrbitParameters}
\end{table}

The formulae can be reproduced from the constructions below using the Weyl orbit and generalized Chebyshev polynomial routines of the Julia package \textsc{ChebyJev} \cite{chebyjev}.

In \cite{chromatic22}, 
the authors have applied the Hermite characterization to compute bounds for set avoiding graphs, 
using the spectral bound from \cite{BdCOV}. 
We combine the new formula for the Hermite matrices and the branching formula from \cite{DMMV} to prove that the bound is sharp for $\RootE[8]$. 

%% file: section2_ImageOfCosine.tex
\section{The $\TTorus$--orbit space of a Weyl group}
\label{preliminaries1}
\setcounter{equation}{0}

For a Weyl group acting multiplicatively on the group algebra of its weight lattice,
the invariant ring is a polynomial algebra.
References for this statement are the book of Bourbaki \cite{bourbaki456} 
and the papers by Steinberg \cite{steinberg75} and Farkas \cite{farkas84}, 
which are summarized and expanded on in the book of Lorenz \cite{lorenz06}. 
The $\TTorus$--orbit space is the orbit space of the multiplicative action. 

\subsection{$\TTorus$--orbit spaces}
\label{subsec_NonlinearActions}

Let $V$ be a finite--dimensional $\R$--vector space with inner product $\sprod{\cdot , \cdot }: V\times V\to \R$, $\weyl$ be a finite subgroup of $\mathrm{GL}(V)$ and $\Weights\subseteq V$ be a full--dimensional $\weyl$--stable lattice, that is, $\Weights \otimes_\Z \R = V$ and $\weyl \, \Weights = \Weights$. 

We fix a $\Z$--module basis $\{\fweight{1},\ldots,\fweight{n}\}$ for $\Weights$, where $n = \dim(V)$. 
%Assume that the lattice $\Weights$ has basis $\{\fweight{1},\ldots,\fweight{n}\}$ as a free $\Z$--module. 
Denote by  $\varphi: \Z^n \to \Weights$ the $\Z$--module isomorphism that takes the standard basis vector $e_i$ to $\fweight{i}$. 
Then $\weyl$ can be represented as $\weyl \subseteq \GLZ$, where the group elements $s\in\weyl$ are replaced by matrices $B$: 
The action on a column vector $\alpha \in \Z^n$ is given by matrix vector multiplication $B\,\alpha := \varphi^{-1}(s(\varphi(\alpha))) =  \alpha_1\,\varphi^{-1}(s(\fweight{1})) + \ldots + \alpha_n\,\varphi^{-1}(s(\fweight{n}))$. 
In other words, the columns of $B$ are $B_{\cdot i} = \varphi^{-1}(s(\fweight{i})) \in \Z^n$. 
%We call $\weyl$ the \textbf{integer representation} of $\weyl$ with respect to $\fweight{1},\ldots,\fweight{n}$. 
%The group $\weyl$ acts on the standard basis vectors $e_i\in\Z^n$ as $\weyl$ acts on the lattice generators $\fweight{i}\in\Weights$. 
%Clearly, this group does not only depend on $\weyl$ itself, but also on the lattice $\Weights$. 

Denote by $\Corootlattice := \{\lambda \in V\,\vert\, \forall \,\weight\in\Weights:\,\sprod{\weight,\lambda} \in \Z\}$ the {dual lattice} of $\Weights$. 
%This is an additive normal subgroup of $V$, acting by translation $u\mapsto u + \lambda$. 
The periodicity domain of a trigonometric polynomial as in \cite[Eq.~(2.1)]{torbits24} is the compact additive group $V/\Corootlattice$. 
Furthermore, the \textbf{compact $n$--torus} $\TTorus^n := \{ x = (x_1,\ldots, x_n)\in \C^n \,\vert\, \forall\, 1\leq i \leq n:\,\nops{x_i} = 1 \}$ is a multiplicative group. 
A group isomorphism between $V/\Corootlattice$ and $\TTorus^n$ is given by $u+\Corootlattice \mapsto (\mexp{\fweight{i},u})_{1\leq i\leq n}$. 

The complexification of $\TTorus^n$ is the \textbf{algebraic $n$--torus} $(\C^*)^n := (\C\setminus\{0\})^n$. %\TTorus^n \otimes_\R \C = 
For $x=(x_1,\ldots,x_n)\in(\C^*)^n$ and a column vector $\alpha=[\alpha_1,\ldots,\alpha_n]^t \in \Z^n$, we define $x^\alpha:=x_1^{\alpha_1}\ldots x_n^{\alpha_n}\in\C^*$. 
Then 
\begin{equation}\label{equation_NonlinearAction}
	\weyl \times (\C^*)^n \longrightarrow (\C^*)^n, \quad
	\left(B, \,x \right) \longmapsto B\star x := x^{B^{-1}}
:=	(x^{B^{-1}_{\cdot 1}},\ldots,x^{B^{-1}_{\cdot n}})
\end{equation}
is a nonlinear action. 
%, where $B_{\cdot i}^{-1}\in\Z^n$ denotes the $i$--th column vector of the inverse matrix $B^{-1}\in\weyl$. 
The orbits are denoted by $\weyl\star x$ and the action $\star$ leaves the compact $n$--torus invariant, that is $\weyl\star\TTorus^n = \TTorus^n$. 
We refer to $\star$ as the \textbf{multiplicative action} of $\weyl$ on the (compact) torus. 

The coordinate ring of $(\C^*)^n$ is the multivariate {Laurent polynomial ring} $\Cx := \C[x_1,x_1^{-1},\ldots, x_n,x_n^{-1}]$. 
%We want to emphasize the computational applicability of our results and the fact that it suffices to take rational coefficients for everything that follows. 
%Hence, we shall work over $\Cx := \Q[x_1,x_1^{-1},\ldots, x_n,x_n^{-1}]$. 
%Note that $\Cx$ is (isomorphic to) the group algebra of the lattice $\Weights$. 
The {monomials} in $\Cx$ are the $x^\alpha = x_1^{\alpha_1} \ldots x_n^{\alpha_n}$ with $\alpha\in\Z^n$ and form the multiplicative unit group of $\Cx$.
The nonlinear action $\star$ induces a linear action on $\Cx$, 
given by its values on the monomial basis
\begin{equation}\label{equation_LinearAction}
	\cdot : 	\begin{array}[t]{ccl}
		\weyl \times \Cx & \to &  \Cx, \\
		\left(B, \,x^\alpha\right) & \mapsto & B\cdot x^\alpha :=x^{B \alpha}.
	\end{array}
\end{equation}
For $f=\sum_\alpha f_\alpha\,x^\alpha\in\Cx$, $B\in\weyl$ and $x\in (\C^*)^n$, we have $(B\cdot f)(x) = \sum_\alpha f_\alpha\,x^{B \alpha} = f(B^{-1} \star x)$. 
The orbits are denoted by $\weyl\cdot f$. 
If $\weyl \cdot f = \{f\}$, then $f$ is called \textbf{$\weyl$--invariant}. 
The set of all $\weyl$--invariant Laurent polynomials is a subring denoted by $\Cx^\weyl$. 
The \textbf{orbit polynomial} associated to $\alpha\in\Z^n$ is 
\begin{equation}\label{defi_orbitpoly} 
	\bigorb{\alpha}
:=	\dfrac{1}{\vert\weyl\vert}\sum\limits_{B\in\weyl} x^{B \alpha}
\in	\Cx^\weyl.
\end{equation}
If $\tilde{\alpha}\in\weyl\alpha$, then $\bigorb{\tilde{\alpha}}=\bigorb{\alpha}$. 
The distinct $\bigorb{\alpha}$ form a basis for $\Cx^\weyl$ as a $\C$--vector space \cite[Eq. (3.4)]{lorenz06}. We have $\bigorb{0}=1$ and, for $\alpha,\beta\in\Z^n$,
\begin{equation}\label{proposition_RecurrenceOrbitPolynomials}
	\bigorb{\alpha}\,\bigorb{\beta}
=	\frac{1}{\nops{\weyl}} \sum\limits_{B\in\weyl}\bigorb{\alpha+B\beta}.
\end{equation}

%As $\Q$--algebras, we have $\Q[\Weights] \cong \Cx$ and $\Q[\Weights]^\weyl \cong \Cx^\weyl$ is finitely generated \cite[Coro. 3.3.2]{lorenz06}. 
As a $\C$--algebra, $\Cx^\weyl$ is finitely generated \cite[Coro. 3.3.2]{lorenz06}. 
A minimal set of generators is called a \textbf{set of fundamental invariants} for $\Cx^\weyl$. 
%Hence, we may assume that $\Cx^\weyl=\Q[ \orb{1},\ldots,\orb{m}]$ for some minimal $m\in\N$. 
%We call $\{\orb{1},\ldots,\orb{m}\}\subseteq\Cx^\weyl$ a \textbf{set of fundamental invariants}. 
%This map is surjective. 
%The image of this map is the variety of the ideal of relations among the $\orb{i}$. 
%Later in this article, the $\orb{i}$ will be algebraically independent with $n=m$ and therefore, $\vartheta$ will be surjective. 
%Note that $\weyl\star\TTorus^n = \TTorus^n$ and so the set of all $\weyl$--orbits $\TTorus^{n}/\weyl$ is well--defined. 
%Analogously to \cite[Ch. 7, \S 4, Thm. 10]{cox13}, one can show the following. 

\begin{lemma}
\label{theorem_OrbitSperation}
Let $\{\orb{1},\ldots,\orb{m}\} \subseteq \Cx^\weyl$ be a set of fundamental invariants. 
The map
\[
	\TTorus^{n}/\weyl\longrightarrow \C^m,\quad
	\weyl \star x\longmapsto(\orb{1}(x),\ldots,\orb{m}(x))
\]
is well--defined and injective.
\end{lemma}

For a fixed set $\{\orb{1},\ldots,\orb{m}\} \subseteq \Cx^\weyl$ of fundamental invariants, we define the associated map 
\begin{equation}\label{eq_orbit_map}
	\bigcos: 
	\begin{array}[t]{ccl}
		(\C^*)^n	&	\to		&	\C^m,\\
		x			&	\mapsto	&	(\orb{1}(x),\ldots,\orb{m}(x)).
	\end{array}
\end{equation}

We call $\Image:=\bigcos(\TTorus^n)$ the \textbf{$\TTorus$--orbit space} of the multiplicative action of $\weyl$ on $\TTorus^n$ w.r.t. $\vartheta$. 

\subsection{Root systems and Weyl groups}

A subset $\Roots\subseteq V$ is called a \textbf{root system} in $V$, if the following conditions hold.
\begin{enumerate}
	\item[R1] The set $\Roots$ is finite, spans $V$ as an $\R$--vector space and does not contain $0$.
	\item[R2] If $\rho, \tilde{\rho} \in \Roots$, then $\langle\tilde{\rho},\rho^\vee\rangle \in \Z$, where $\rho^\vee:=\frac{2\,\rho}{\langle\rho,\rho\rangle}$.
	\item[R3] If $\rho, \tilde{\rho} \in \Roots$, then $s_\rho(\tilde{\rho}) \in \Roots$, where $s_\rho$ is the reflection $ s_\rho(u) := u - \langle u,\rho^\vee\rangle \rho$ for $u \in  V$.
\end{enumerate}
Furthermore, $\Roots$ is said to be \textbf{reduced}, if the following condition holds.
\begin{enumerate}
\item[R4] For $\rho \in \Roots$ and $c \in \R$, we have $c\rho \in \Roots$ if and only if $c = \pm 1$. $\phantom{\frac{1}{2}}$
\end{enumerate}
We assume that the ``reduced'' property R4 is always fulfilled when we speak of a ``root system''. 

%The elements of $\Roots$ are called \textbf{roots} and the \textbf{rank} of $\Roots$ is $\rank(\Roots):=\dim(V)$. 
The \textbf{Weyl group} $\weyl$ of $\Roots$ is the group generated by the reflections $s_\roots$ for $\roots \in \Roots$. 
This is a finite subgroup of the orthogonal group on $V$ with respect to the inner product $\sprod{\cdot , \cdot }$. 
The orbits are denoted by $\weyl \, u$ for $u\in V$. 
The \textbf{rank} of $\Roots$ is the dimension of $V$. 

A \textbf{weight} of $\Roots$ is an element $\weight\in V$, such that, for all $\roots\in\Roots$, we have $\sprod{\weight,\roots^\vee}  \in \Z$. 
%By the ``crystallographic'' property R2, every root is a weight. 
The \textbf{weight lattice} $\Weights$ is the set of all weights and a full--dimensional $\weyl$--lattice. 

Let $n=\dim(V)$ and $\Base=\{\rho_1,\ldots,\rho_n\}\subseteq \Roots$ be a subset with the following properties.
\begin{enumerate}
\item[B1] The set $\Base$ is an $\R$--vector space basis for $V$.
\item[B2] For every $\rho \in \Roots$, there exists $\alpha \in \N^n$, such that $\rho = \alpha_1\,\rho_1 + \ldots +\alpha_n \, \rho_n$ or $\rho = -\alpha_1\,\rho_1 - \ldots -\alpha_n \,\rho_n$. 
\end{enumerate}
Such a set $\Base$ always exists and is called \textbf{base} \cite[Ch. VI, \S 1, Thm. 3]{bourbaki456}. 
The \textbf{fundamental weights} are the $\fweight{1}, \ldots , \fweight{n} \in \Weights$, such that, for $1\leq i,j \leq n$, we have $\sprod{ \fweight{i}, \roots_j^\vee} = \delta_{i,j}$. 
They form a $\Z$--module basis for $\Weights$. 

\begin{lemma}
\label{remark_PermutationOrb2}
Denote by $\mathfrak{S}_n$ the symmetric group on $n$ points. 
There exists a permutation $\sigma\in\mathfrak{S}_n$ of order at most $2$, such that, for all $1 \leq i \leq n$, we have $-\fweight{i} \in \weyl \, \fweight{\sigma(i)}$.
\end{lemma}

%\subsubsection{Decomposition in irreducible components}
%\label{subsec_IrreducibleRootsystems}

Assume that $V=V^{(1)}\oplus\ldots\oplus V^{(k)}$ is the direct sum of proper orthogonal subspaces and that, for each $1\leq i\leq k$, there is a root system $\Roots^{(i)}$ in $V^{(i)}$. 
Then $\Roots^{(1)}\cup\ldots\cup\Roots^{(k)}$ is a root system in $V$ called the \textbf{direct sum} of the $\Roots^{(i)}$. 
If a root system is not the direct sum of at least two root systems, then it is called \textbf{irreducible} \cite[Ch. VI, \S 1.2]{bourbaki456}.

Every root system can be uniquely decomposed into irreducible ones \cite[Ch. VI, \S 1, Prop. 6, 7]{bourbaki456}. 
There exist nine types of irreducible root systems, namely the four families $\RootA$, $\RootB$, $\RootC$, $\RootD$ and the exceptional cases $\RootE[6]$, $\RootE[7]$, $\RootE[8]$, $\RootF[4]$, $\RootG[2]$, see \cite[Ch. VI, \S 4, Thm. 3]{bourbaki456} and \cite[Pl. I -- IX]{bourbaki456}. 
%In terms of Dynkin graphs, the root systems $\RootC[2]$ and $\RootB[2]$ are equal. 
%We keep both to observe later that the $\TTorus$--orbit spaces are the same, see \Cref{example_figureC2,example_figureB2}.

%It is also convenient to define $\RootC[1]$ as the root system $\Roots = \{2,-2\} \subseteq \R$ with weight lattice $\Weights=\Z$ as well as $\RootC[2]$ as the root system from \Cref{example_rootsystemC2} with weight lattice $\Weights=\Z^2$.

\subsection{Chebyshev polynomials}

For the remainder of this article, $\weyl$ is the Weyl group of a root system. 
We fix a set of fundamental weights $\{\fweight{1},\ldots,\fweight{n}\}$ as a $\Z$--module basis of the weight lattice $\Weights$. 
Thus, we may write $\weyl \subseteq \GLZ$ as in \Cref{subsec_NonlinearActions}. 
%The goal is to describe the image $\vartheta(\TTorus^n)$. 
%In the previous subsection, we did not use the fact that $\weyl$ comes from a Weyl group. 
%Everything that was stated so far follows merely from the fact that we are dealing with finite groups of integer matrices. 
%The integer representation is denoted by $\weyl$. 
We already know that $\Cx^\weyl$ is a finitely generated $\C$--algebra, but we need to fix a set of generators in order to define the $\TTorus$--orbit space. 
%Not only does the following theorem state that this is an admissible choice for fundamental invariants, but that $\Cx^\weyl$ as an algebra has a particularly nice structure.

\begin{theorem}
\label{theorem_BourbakiGenerators}
\cite[Ch. VI, \S 3, Thm. 1]{bourbaki456} 
The orbit polynomials $\bigorb{e_1}, \ldots, \bigorb{e_n}$ are algebraically independent and 
$\{\bigorb{e_1}, \ldots, \bigorb{e_n}\} \subseteq \Cx^\weyl$ is a set of fundamental invariants. 
\end{theorem}

%\begin{theorem}
%Let $S\in\Z^{n\times n}$, such that $B^t\,S\,B = S$ whenever $B\in\weyl$ and let $M\in\CX^{n\times n}$, such that $M(\bigorb{e_1}, \ldots, \bigorb{e_n})_{i,j} = - (\nabla \bigorb{e_i})^t \, S \, \nabla \bigorb{e_j} \in \Cx^\weyl$. 
%For $z\in\C^n$, we have $z\in\TTorus^n//\weyl$ if and only if $M(z)$ is positive semi--definite. 
%\end{theorem}

%Thanks to \Cref{theorem_BourbakiGenerators}, we can define a family of multivariate polynomials, which generalize the univariate Chebyshev polynomials. 
%In particular, $\{\orb{1},\ldots,\orb{n}\}$ is a set of fundamental invariants with $m=n$, justifying the notation. 

For $1 \leq i \leq n$, we denote by $\orb{i} := \bigorb{e_i}$ from now on the orbit polynomial associated to $e_i\in\Z^n$. 
%According to \Cref{theorem_OrbitSperation}, the image of the compact $n$--torus $\bigcos(\TTorus^n)$ is in bijection to the set of orbits $\TTorus^n/\weyl$, where $\weyl$ acts by the multiplicative action $\star$ on $\TTorus^n$. 
Let $\vartheta$ be the associated map from \Cref{eq_orbit_map} with $n=m$. 
By \Cref{theorem_OrbitSperation}, the $\TTorus$--orbit space $\Image = \bigcos(\TTorus^n)$ of the multiplicative action of $\weyl$ on $\TTorus^n$ w.r.t. $\vartheta$ is in bijection to $\TTorus^n/\weyl$. 
Since the $\orb{i}$ are algebraically independent and $\TTorus^n$ is Zariski dense in $(\C^*)^n$, the image $\Image$ is Zariski dense in $\C^n$.
%Recall from \cite[Ch. VI, \S 2, Prop. 1]{bourbaki456} that the group product of $\weyl$ by the dual lattice $\Corootlattice$ of $\Weights$ is semi--direct. 
%Thus, $\Image$ is also in bijection to $V/(\weyl\ltimes\Corootlattice)$. 

By \Cref{theorem_BourbakiGenerators}, $\Cx^{\weyl} = \C[\orb{1},\ldots,\orb{n}]$ is a polynomial algebra. 
Hence, for every $\alpha\in\Z^n$, there is a unique polynomial $T_\alpha\in\C[z_1,\ldots,z_n]$, 
so that the orbit polynomial $\bigorb{\alpha}$ can be written as 
\begin{equation}\label{eq_cheby_poly}
	\bigorb{\alpha}(x) = T_{\alpha}(\orb{1}(x), \ldots, \orb{n}(x)) .
\end{equation}
The polynomial $T_\alpha$ can be computed recursively via the recurrence formula from \Cref{proposition_RecurrenceOrbitPolynomials}. 
Note that the monomials occurring in $\bigorb{\alpha}$ all have the same coefficient, namely $1/\nops{\weyl\alpha} \in \Q$. 
In particular, $T_\alpha$ has rational coefficients. 
To describe the $\TTorus$--orbit space, we can therefore work over the multivariate polynomial ring $\QX:=\Q[z_1,\ldots,z_n]$. %, which emphasizes the computational advantages. 

\begin{definition}\label{defi_ChebyPoly1}
The \textbf{generalized Chebyshev polynomial of the first kind} associated to $\alpha\in\Z^n$ is the unique $T_{\alpha} \in \QX$ from \emph{\Cref{eq_cheby_poly}}.  
\end{definition}

For every $\tilde{\alpha}\in\Z^n$, there exists a unique $\alpha\in\N^n$, such that $\tilde{\alpha}\in\weyl\alpha$ \cite[Ch. VI, \S 1, Thm. 2]{bourbaki456}. 
In particular, $\{T_{\alpha}\,\vert\,\alpha\in\N^n\}$ is a $\Q$--vector space basis for $\QX$. 
By the definition, we have $T_0=1,T_{e_1}=z_1,\ldots,T_{e_n}=z_n$. 
For higher degrees, $T_\alpha$ depends on the type of the root system. 

\begin{example}
	For $n=1$, there is only one integral Weyl group representation, namely $\weyl=\{\pm 1\}$. 
	Thus, $T_\ell \left({(x+x^{-1})}/{2}\right) = {(x^\ell+x^{-\ell})}/{2}$ defines the univariate Chebyshev polynomial associated to $\ell\in\N$. 
	
	The generalized Chebyshev polynomials of the first kind for type $\RootA[2]$ are
	\begin{gather*}
		T_{0 2} = 3\,z_2^2 - 2\,z_1, \,
		T_{1 1} = 3/2\,z_1\,z_2 - 1/2, \, 
		T_{2 0} = 3\,z_1^2 - 2\,z_2, \,
		T_{0 3} = 9\,z_2^3 - 9\,z_1\,z_2 + 1, \\
		T_{1 2} = 9/2\,z_1\,z_2^2 - 3\,z_1^2 - 1/2\,z_2, \,
		T_{2 1} = -3\,z_2^2 - 1/2\,z_1 + 9/2\,z_1^2\,z_2, \,
		T_{3 0} = 9\,z_1^3 - 9\,z_1\,z_2 + 1, \, \ldots
	\end{gather*}
	The generalized Chebyshev polynomials of the first kind for type $\RootC[2]$ are
	\begin{gather*}
		T_{0 2} = -8\,z_1^2 + 4\,z_2^2 + 4\,z_2 + 1, \, 
		T_{1 1} = 2\,z_1\,z_2 - z_1, \, 
		T_{2 0} = 4\,z_1^2 - 2\,z_2 - 1, \,
		T_{0 3} = -48\,z_1^2\,z_2 + 16\,z_2^3 + 24\,z_2^2 + 9\,z_2, \\
		T_{1 2} = -16\,z_1^3 + 8\,z_1\,z_2^2 + 6\,z_1\,z_2 + 3\,z_1, \, 
		T_{2 1} = 8\,z_1^2\,z_2 - 4\,z_2^2 - 3\,z_2, \,
		T_{3 0} = 16\,z_1^3 - 12\,z_1\,z_2 - 3\,z_1, \, \ldots
	\end{gather*}
\end{example}

\subsection{Real embedding}

We aim to describe $\Image$ as a compact semi--algebraic set in $\R^n$. 
For $x\in\TTorus^n$ and $1\leq i\leq n$, we observe
\begin{equation}
	\overline{\orb{i}(x)}
	=	\orb{i}(-I_n\star x)
	=	(-I_n\cdot\orb{i})(x)
	=	\orb{\sigma(i)}(x), 
\end{equation}
where $\sigma\in\mathfrak{S}_n$ is the permutation from \Cref{remark_PermutationOrb2}. 
If $\sigma$ is the identity, all fundamental invariants take real values on $\TTorus^n$.
The irreducible types with nontrivial $\sigma$ are $\RootA[r]$ for $r\geq2$, $\RootD[r]$ for odd $r\geq5$, and $\RootE[6]$.

We fix this circumstance in a straightforward manner: 
When $j=\sigma(j)$, we set $\rorb{j} := \orb{j} \in \Cx$. 
When $j < \sigma(j)$, we replace the $j$--th, respectively $\sigma(j)$--th, coordinate of $\bigcos$ by 
$\rorb{j} := (\orb{j} + \orb{\sigma(j)})/2 \in \Cx$, respectively 
$\rorb{\sigma(j)} := (\orb{j} - \orb{\sigma(j)})/(2\mathrm{i}) \in \Cx$. 
For $x\in\TTorus^n$, we have $\rorb{j}(x) = \Re(\orb{j}(x))\in\R$ and $\rorb{\sigma(j)}(x) = \Im(\orb{j}(x))\in\R$.
Thus, the image of the map
\begin{equation}\label{equation_RealBigCos}
\rbigcos:
\TTorus^{n}\longrightarrow\R^{n}, \quad
x\longmapsto \left( \rorb{1}( x),\ldots, \rorb{n}( x)\right)
\end{equation}
is contained in the cube $[-1,1]^n\subseteq \R^n$. 
We denote this image by $\rImage$ and call it the \textbf{real $\TTorus$--orbit space} of the multiplicative action of $\weyl$ on $\TTorus^n$. 
On $\rImage$, we define the \textbf{real generalized Chebyshev polynomials}.

\begin{proposition}
\label{eq_RealPartCheby}
\cite{torbits24}
Let $\alpha,\conj{\alpha}\in\N^n$ with $-\alpha\in\weyl\conj{\alpha}$.
If $\alpha=\conj{\alpha}$, there is a unique $\TT_\alpha\in\Q[\widehat{z}]$ such that $T_\alpha(\bigcos(x))=\TT_\alpha(\rbigcos(x))$ on $\TTorus^n$.
If the weights are distinct, let $\alpha$ be the lexicographically larger one. There exist unique polynomials $\TT_\alpha,\TT_{\conj{\alpha}}\in\Q[\widehat{z}]$ such that
\[
	T_{{\alpha}}	(\bigcos(x))
=	\TT_{{\alpha}}	(\rbigcos(x)) + \mathrm{i} \, \TT_{\conj{\alpha}}	(\rbigcos(x))
\tbox{and}
	T_{\conj{\alpha}}	(\bigcos(x))
=	\TT_{{\alpha}}	(\rbigcos(x)) - \mathrm{i}\, \TT_{\conj{\alpha}}	(\rbigcos(x)) .
\]
\end{proposition}

\begin{example}\label{example_A2Cheb}
If $\Roots$ is of type $\RootB$, $\RootC$ or $\RootG[2]$, then $-I_n\in\weyl$ and thus it is not necessary to distinguish. 

%The same holds for $\RootD$ whenever 
The same holds for type $\RootD$ with $n$ even. For $n$ odd, the weights $k\,e_i$ with $1\leq i\leq n-2$ are fixed under opposition, and the last two coordinates are changed to $\widehat{z}_{n-1}=(z_{n-1}+z_n)/2$ and $\widehat{z}_{n}=(z_{n-1}-z_n)/(2\mathrm{i})$.

For $\RootA[r]$ and $i<r+1-i$, we have $\TT_{k\,e_i}(\widehat{z})=(T_{k\,e_i}(z)+T_{k\,e_{r+1-i}}(z))/2$, with $\widehat{z}_{i}=(z_i+z_{r+1-i})/2$ and $\widehat{z}_{r+1-i}=(z_i-z_{r+1-i})/(2\mathrm{i})$.

Specifically, for type $\RootA[2]$ with Weyl group $\weyl\cong \mathfrak{S}_3$, we have $-e_1\in\weyl\,e_2 \subseteq \Z^2$ 
%Using the notation of \emph{\Cref{eq_RealPartCheby}}, this means that 
%\[
%	\widehat{ \begin{bmatrix} a \\ b \end{bmatrix} }
%=	\begin{bmatrix} b \\ a \end{bmatrix}
%\]
%for $a,b\in\N$. 
and the generalized Chebyshev polynomials of degree $2$ are
\[
	T_{0 2}	=	3\,z_2^2 - 2\,z_1,		\quad
	T_{1 1}	=	3/2\,z_1\, z_2 - 1/2,	\quad
	T_{2 0}	=	3\,z_1^2 - 2\,z_2		\in \QX .
\]
After substitution $z_1\mapsto \widehat{z}_1+\mathrm{i}\,\widehat{z}_2,\,z_2\mapsto \widehat{z}_1-\mathrm{i}\,\widehat{z}_2$, we obtain
\[
T_{2 0},\,T_{0 2} = (3\,\widehat{z}_1^2 - 3\,\widehat{z}_2^2 - 2\,\widehat{z}_1)	\pm \mathrm{i} \, (6\, \widehat{z}_1\,\widehat{z}_2 + 2\,\widehat{z}_2), \quad
T_{1 1} = (3/2\,\widehat{z}_1^2+3/2\,\widehat{z}_2^2-1/2),
\]
and thus the new polynomials from \emph{\Cref{eq_RealPartCheby}} are
\[
	\TT_{0 2} =		6\, \widehat{z}_1\,\widehat{z}_2 + 2\,\widehat{z}_2,	\quad
	\TT_{1 1} =		3/2\,\widehat{z}_1^2+3/2\,\widehat{z}_2^2-1/2,		\quad
	\TT_{2 0} =		3\,\widehat{z}_1^2 - 3\,\widehat{z}_2^2 - 2\,\widehat{z}_1			
	\in 			\Q[\widehat{z}].
\]
Those assume real values on $\rImage$, which is the ``deltoid'' depicted in \cite[Fig.~5]{torbits24} as a subset of $\R^2$. 
%At higher degrees, the real generalized Chebyshev polynomials of the first kind associated to $\RootA[2]$ are
%\begin{gather*}
%\TT_{0 3} = 27\,\widehat{z}_1^2\,\widehat{z}_2-9\,\widehat{z}_2^3, \quad 
%\TT_{1 2} = 6\,\widehat{z}_1\,\widehat{z}_2-1/2\,\widehat{z}_2+9/2\,\widehat{z}_1^2\,\widehat{z}_2+9/2\,\widehat{z}_2^3, \\
%\TT_{2 1} = -3\,\widehat{z}_1^2+3\,\widehat{z}_2^2-1/2\,\widehat{z}_1+9/2\,\widehat{z}_1^3+9/2\,\widehat{z}_1\,\widehat{z}_2^2, \quad 
%\TT_{3 0} = 9\,\widehat{z}_1^3-27\,\widehat{z}_1\,\widehat{z}_2^2-9\,\widehat{z}_1^2-9\,\widehat{z}_2^2+1, \\
%\TT_{0 4} = 108\,\widehat{z}_1^3\,\widehat{z}_2-108\,\widehat{z}_1\,\widehat{z}_2^3-36\,\widehat{z}_1^2\,\widehat{z}_2-36\,\widehat{z}_2^3-12\,\widehat{z}_1\,\widehat{z}_2+4\,\widehat{z}_2, \\
%\TT_{1 3} = 27/2\,\widehat{z}_2^3-5/2\,\widehat{z}_2+27\,\widehat{z}_1\,\widehat{z}_2^3+27/2\,\widehat{z}_1^2\,\widehat{z}_2+27\,\widehat{z}_1^3\,\widehat{z}_2-3\,\widehat{z}_1\,\widehat{z}_2, \\
%\TT_{2 2} = -18\,\widehat{z}_1^3-1/2+54\,\widehat{z}_1\,\widehat{z}_2^2+6\,\widehat{z}_1^2+6\,\widehat{z}_2^2+27/2\,\widehat{z}_1^4+27\,\widehat{z}_1^2\,\widehat{z}_2^2+27/2\,\widehat{z}_2^4, \\
%\TT_{3 1} = -27/2\,\widehat{z}_1^3-27/2\,\widehat{z}_1\,\widehat{z}_2^2+5/2\,\widehat{z}_1-3/2\,\widehat{z}_1^2+3/2\,\widehat{z}_2^2+27/2\,\widehat{z}_1^4-27/2\,\widehat{z}_2^4, \\ 
%\TT_{4 0} = 27\,\widehat{z}_1^4-162\,\widehat{z}_1^2\,\widehat{z}_2^2+27\,\widehat{z}_2^4-36\,\widehat{z}_1^3-36\,\widehat{z}_1\,\widehat{z}_2^2+6\,\widehat{z}_1^2-6\,\widehat{z}_2^2+4\,\widehat{z}_1,\,\ldots
%\end{gather*}
\end{example}

%% file: section3_symmetricpolynomialsandroots.tex
\section{Symmetric polynomial systems}
\label{section:symmetricpolynomialsandroots}
\setcounter{equation}{0}

In order to give a polynomial description for the $\TTorus$--orbit space $\Image$ of a Weyl group $\gva$, our first step is to characterize when a symmetric polynomial system has a solution in the compact torus. 
The present section should be regarded as a toolbox for the proofs of the main results. 

For $1\leq i \leq n$, we denote by $\sigma_i(y_1,\ldots,y_n) = \sum_{\nops{K}=i} \prod_{k\in K} y_k$ the $i$--th elementary symmetric function in $n$ indeterminates $y_i$, where $K$ ranges over all subsets of $\{1,\ldots,n\}$ with cardinality $i$. 
We use the symmetric polynomial system from \cite{torbits24}
\[
\mathrm{(II)}\quad
\sigma_i\left(\frac{y_1+y_1^{-1}}{2},\ldots,\frac{y_n+y_n^{-1}}{2}\right)
=(-1)^i\,c_i
\quad (1\leq i\leq n),\qquad c_1,\ldots,c_n\in\R .
\]
The goal is to determine whether the solutions $y=(y_1,\ldots,y_n)$ of system $\mathrm{(II)}$ are contained in $\TTorus^n$.
Later, the $y_i$ will be multivariate monomials in $\Cx$. Their values at a point $x$ with $\bigcos(x)=z$ will give a solution of the corresponding symmetric system.

\subsection{Solutions in the compact torus}

%First, we show that a solution always exists and it is unique. 
For now, $x$ is a univariate indeterminate. 
Recall Vieta's formula
\[
\prod_{k=1}^n(x-y_k)=x^n+\sum_{i=1}^n(-1)^i\,\sigma_i(y_1,\ldots,y_n)\,x^{n-i}.
\]

\begin{lemma}
	\label{Correspondence2S}
	\cite{torbits24}
	\begin{enumerate}
		\item The map
		\[
		\C^*\longrightarrow\C,\quad
		x\longmapsto\frac{x+x^{-1}}{2}
		\]
		is surjective and the preimage of the real interval $[-1,1] \subseteq \R$ is $\TTorus$.
		\item System $\mathrm{(II)}$ has a unique solution $y\in(\C^*)^n$ up to permutation and inversion of its coordinates $y_i$. 
	\end{enumerate}
\end{lemma}

From now on, we speak of ``the'' solution of system $\mathrm{(II)}$.

\begin{proposition}
	\label{SolutionsSystemII}
	\cite{torbits24}
	For $c_1,\ldots,c_n \in\R$, the corresponding solution of system $\mathrm{(II)}$ is contained in $\TTorus^n$ if and only if all the roots of the univariate polynomial
	\[
	x^n+c_1\,x^{n-1}+\ldots+c_{n-1}\,x+c_n
	\]
	are contained in $[-1,1]$.
\end{proposition}

\subsection{Characterization via Hermite quadratic forms}
\label{subsec_SturmSylvester}

Let $p,q\in\Rt$ be univariate polynomials with $p\neq 0$. The multiplication by $q$ in the $\R$--algebra $\Rt/\langle p \rangle$ is
\[
m_q:
\begin{array}[t]{ccl}
	\Rt/\langle p \rangle	&	\to		&	\Rt/\langle p\rangle , \\
	f + \langle p \rangle	&	\mapsto	&	q \, f + \langle p \rangle .
\end{array}
\]
A classical result, usually referred to as Sylvester's version of Sturm's theorem, allows us to effectively characterize when a univariate polynomials has all of its roots in $[-1,1]$.

\begin{theorem}
	\label{HermiteCharacterization}
	Assume that $p$ and $q$ have no common nonreal root.
	All the roots of $p$ are contained in $S(q):=\{ x \in\R \,\vert\, q(x) \geq 0 \}$ if and only if the Hermite quadratic form
	\[
	\Rt/\langle p \rangle\longrightarrow\R , \quad
	f+\langle p \rangle\longmapsto\trace (m_{q\,f^2})
	\]
	is positive semi--definite.
\end{theorem}
\begin{proof}
	The trace is the sum of $q(\lambda)f(\lambda)^2$ over the roots $\lambda$ of $p$, counted with multiplicity.
	If every root is in $S(q)$, each summand is nonnegative.
	Conversely, a real root with $q(\lambda)<0$ gives a negative value of the form by interpolating $f(\lambda)=1$ and taking $f=0$ at the other distinct roots.
	If $\lambda$ is nonreal, then $q(\lambda)\neq0$ by hypothesis.
	Choose $f(\lambda)$ so that $q(\lambda)f(\lambda)^2=-1$, take the conjugate value at $\overline{\lambda}$ and take zero at the other distinct roots.
	The interpolation polynomial has real coefficients and the form is negative.
\end{proof}

Finally, we compute the matrix of the Hermite quadratric form. 
If $p=x^n+c_1\,x^{n-1}+\ldots+c_{n-1}\,x+c_n$, then the matrix of the multiplication $m_x$ in $\Rt/\langle p \rangle$ in the basis $\{1,x,\ldots,x^{n-1}\}$ is the companion matrix
\begin{equation}\label{equation_CompMatrix}
	\begin{bmatrix}
		0		&			&	0		&	-c_n	\\
		1		&	\ddots	&			&	\vdots	\\
		&	\ddots	&	0		&	-c_2	\\
		0		&			&	1		&	-c_1	
	\end{bmatrix}
\end{equation}
of $p$, because $x\,x^i=x^{i+1}$ whenever $0\leq i\leq n-2$ and $x\,x^{n-1} = x^n\equiv-c_1\,x^{n-1}-\ldots-c_{n-1}\,x-c_n \mbox{  mod  } \langle p \rangle$.

\begin{corollary}
	\label{Corollary_SolutionsSystemII}
	For $c_1,\ldots,c_{n} \in\R$, denote by $C\in\R^{n\times n}$ the matrix from \emph{\Cref{equation_CompMatrix}}. 
	Then the solution of system $\mathrm{(II)}$ is contained in $\TTorus^n$ if and only if $H\succeq0$, where $H\in\R^{n\times n}$ has entries $H_{ij} = \trace(C^{i+j-2}-C^{i+j})$.
\end{corollary}

%% file: section_F.tex
\section{Type \texorpdfstring{\RootF[4]}{F4}}
\label{section_proofF}
\setcounter{equation}{0}

By \cite[Planche VIII]{bourbaki456}, $\RootF[4]$ is a root system in $\R^4$ with fundamental weights
\begin{equation}\label{equation_WeightsRootsF}
	\fweight{1} = \varepsilon_1+\varepsilon_2, \quad
	\fweight{2} = 2\,\varepsilon_1+\varepsilon_2+\varepsilon_3, \quad
	\fweight{3} = (3\,\varepsilon_1+\varepsilon_2+\varepsilon_3+\varepsilon_4)/2, \quad
	\fweight{4} = \varepsilon_1 .
\end{equation}
Here, the $\varepsilon_i$ are the standard basis vectors in $\R^4$.
The long roots $\pm\varepsilon_i\pm\varepsilon_j$ for $1\leq i<j\leq 4$ form a root system of type $\RootD[4]$.
The short coroots $\pm 2\,\varepsilon_i$ and $\pm\varepsilon_1\pm\varepsilon_2\pm\varepsilon_3\pm\varepsilon_4$ are contained in the lattice spanned by the long coroots.
Thus, the two root systems have the same coroot lattice and the same weight lattice
\[
	\Weights=\Z^4+\Z\,(\varepsilon_1+\varepsilon_2+\varepsilon_3+\varepsilon_4)/2 .
\]
Since $-\mathrm{Id}$ is contained in the Weyl group of $\RootD[4]$, 
we have $-\fweight{i}\in\weyl\,\fweight{i}$ for all $1\leq i\leq 4$. 
The rank is $4$, the ring of Laurent polynomials is $\Cx=\C[x_1,x_1^{-1},\ldots,x_4,x_4^{-1}]$, 
and the polynomial ring is $\QX=\Q[z_1,\ldots,z_4]$.

\subsection{Orbit polynomials}

The orbit $\weyl\,\fweight{4}$ consists of the $24$ short roots. By \Cref{equation_WeightsRootsF}, 
the corresponding orbit $\gva\cdot x_4$ consists of $12$ monomials and their inverses. 
The $12$ monomials are 
\begin{equation}\label{eq_monomialsF}
	y_1:=x_4,\quad y_2:=x_1\,x_4^{-1},\quad y_3:=x_2\,x_1^{-1}\,x_4^{-1},\quad y_4:=x_3^2\,x_2^{-1}\,x_4^{-1},
\end{equation}
and 
\begin{equation}
	x_3\,x_4^{-1}\prod_{i\in I} y_i^{-1}\qquad\mbox{with}\qquad I\subseteq\{2,3,4\} , 
\end{equation}
denoted by $y_5,\ldots,y_{12}$.
For $1\leq i\leq 12$, let $\sigma_i$ be the $i$--th elementary symmetric function in $12$ indeterminates 
and recall that $\orb{i}=\bigorb{e_i}$ for $1\leq i\leq 4$. 

\begin{proposition}
\label{OrbitSumsF4}
Let $\sigma_i$ in the following equations be evaluated at
$\left((y_1+y_1^{-1})/2,\ldots,(y_{12}+y_{12}^{-1})/2\right)$.
In $\Cx$, we have
\begingroup
\allowdisplaybreaks[1]
\begin{align*}
	\sigma_{1} &= 12\,\bigorb{e_4} , \\
	\sigma_{2} &= 24\,\bigorb{e_4} + 24\,\bigorb{e_3} + 18\,\bigorb{e_1} , \\
	\sigma_{3} &= 4\,\bigorb{0} + 36\,\bigorb{e_4} + 12\,\bigorb{2\,e_4} + 84\,\bigorb{e_3} \\
	&\quad + 12\,\bigorb{e_2} + 36\,\bigorb{e_1} + 36\,\bigorb{e_1+e_4} .
\end{align*}
\begin{align*}
	64\,\sigma_{12} &= \bigorb{0} + 15\,\bigorb{2\,e_4} + 3\,\bigorb{4\,e_4} + 21\,\bigorb{2\,e_3} \\
	&\quad + 3\,\bigorb{2\,e_3+2\,e_4} + 3\,\bigorb{2\,e_2} + 9\,\bigorb{2\,e_1} + 9\,\bigorb{2\,e_1+2\,e_4} .
\end{align*}
\endgroup
\end{proposition}
\begin{proof}
Expanding $\sigma_i$ amounts to choosing $i$ of the opposite pairs of monomials and one monomial in each chosen pair.
Each choice contributes $2^{-i}$ times the product of the chosen monomials.
Since $\gva$ permutes the pairs, the sum is invariant, and averaging each product $x^\alpha$ gives $\bigorb{\alpha}$.
Grouping the sums of exponents by their dominant representatives gives the displayed equations.
\end{proof}

\subsection{Hermite characterization with standard monomials}

We now characterize, whether a given point $z$ is contained in the $\TTorus$--orbit space $\Image$ of $\gva$, that is,
if the equations $\orb{i}(x)=z_i$ for $1\leq i\leq 4$ have a solution $x\in\TTorus^4$.
By \Cref{OrbitSumsF4,eq_cheby_poly}, we obtain $c_1,\ldots,c_{12}\in\QX$ by writing
\begin{equation}\label{eq_CompCoefficientsF}
	c_i(\orb{1},\ldots,\orb{4})
	= (-1)^i\,\sigma_i\left(\frac{y_1+y_1^{-1}}{2},\ldots,\frac{y_{12}+y_{12}^{-1}}{2}\right)
	\quad (1\leq i\leq 12)
\end{equation}
in terms of the fundamental invariants.

The map $\bigcos:(\C^*)^4\to\C^4$ is surjective, since $\Cx$ is integral over its invariant ring $\C[\orb{1},\ldots,\orb{4}]$.
For a point $x$ with $\bigcos(x)=z$, \Cref{eq_CompCoefficientsF} gives a solution $(y_1(x),\ldots,y_{12}(x))$ of system $\mathrm{(II)}$ with coefficients $c_i(z)$.
This solution lies in $\TTorus^{12}$ if and only if $x\in\TTorus^4$, since $y_1,y_2,y_3$ and $x_3\,x_4^{-1}$ recover $x_1,\ldots,x_4$ by monomial products.
Applying \Cref{Corollary_SolutionsSystemII} gives the following result.

\begin{theorem}
\label{HermiteCharacterizationF4}
Define the matrix polynomial $H\in\QX^{12\times 12}$ by
\begin{align*}
H(z)_{ij}	&=	\trace(C(z)^{i+j-2}-C(z)^{i+j}),
\tbox{where}
C(z)		=
\begin{bmatrix}
0		&	\cdots	&	0		&	-c_{12}(z)	\\
1		&			&	0		&	-c_{11}(z)	\\
		&	\ddots	&			&	\vdots		\\
0		&			&	1		&	-c_1(z)
\end{bmatrix}
\end{align*}
and $c_1,\ldots,c_{12}\in\QX$ are given by \Cref{eq_CompCoefficientsF}.
Then $\Image=\rImage=\{z\in\R^4\,\vert\,H(z)\succeq 0\}$.
\end{theorem}

%% file: section_E6.tex
% !TEX root = Hermite.tex

\section{Type \texorpdfstring{\RootE[6]}{E6}}
\label{section_proofE6}
\setcounter{equation}{0}

In the numbering of \cite[Planche V]{bourbaki456}, the stabilizer of $\fweight{1}$ is generated by the simple reflections other than the first.
Indeed, the stabilizer of a point in the closed Weyl chamber is generated by the reflections in the walls that contain it.
Deleting the first node gives type $\RootD[5]$, so the orbit of $\fweight{1}$ has $51840/(2^4\,5!)=27$ elements.
The opposition involution $-w_0$ induces an automorphism of the Dynkin diagram.
Each simple reflection changes a weight by an element of the root lattice. Thus the Weyl group acts trivially on the weight lattice modulo the root lattice, while negation acts nontrivially on this group of order $3$.
Thus $-w_0$ interchanges nodes $1$ and $6$ and nodes $3$ and $5$, fixing nodes $2$ and $4$.
In particular, the negative of the orbit of $\fweight{1}$ is the orbit of $\fweight{6}$, and these orbits are disjoint since their dominant representatives are distinct.
Thus $\weyl e_1\cup\weyl e_6$ consists of $27$ opposite pairs in fundamental weight coordinates.
We first give the orbit expansions, which we shall also use for $\RootE[7]$ and $\RootE[8]$.

\subsection{Orbit polynomials}

Let $e_j$ be the coordinate vector of a fundamental weight of a root system of rank $r$.
Choose one representative $\lambda_a$ from each of the $n$ opposite pairs in $\gva e_j\cup(-\gva e_j)$ and let $y_a=x^{\lambda_a}$ for $1\leq a\leq n$.
For $1\leq i\leq n$, let $\sigma_i$ be the $i$--th elementary symmetric function in $n$ indeterminates, evaluated below at $b_a=(y_a+y_a^{-1})/2$.

\begin{proposition}
\label{OrbitSumsE6}
In $\Cx$, we have
\begin{equation}\label{eq_OrbitSums_E}
	\sigma_i(b_1,\ldots,b_n)
	=\frac{1}{2^i}\sum_{\alpha\in\N^r}\nops{\gva\alpha}\,
	[t^i x^\alpha]\prod_{a=1}^n\bigl(1+t(y_a+y_a^{-1})\bigr)\,\bigorb{\alpha}
	\quad (1\leq i\leq n),
\end{equation}
where $[t^i x^\alpha]$ denotes coefficient extraction and the sum is over the dominant exponents occurring in the product.
For $\RootE[6]$, we take $j=1$ and $n=27$. The first three identities and the last one are
\begingroup
\allowdisplaybreaks[1]
\begin{align*}
2\,\sigma_1
	&=27\,(\bigorb{e_1}+\bigorb{e_6}),\\
4\,\sigma_2
	&=135\,(\bigorb{e_1}+\bigorb{e_6})+432\,\bigorb{e_2}
	+216\,(\bigorb{e_3}+\bigorb{e_5})+270\,\bigorb{e_1+e_6},\\
8\,\sigma_3
	&=90\,\bigorb{0}+1080\,(\bigorb{e_1}+\bigorb{e_6})
	+2160\,\bigorb{e_2}+4320\,(\bigorb{e_3}+\bigorb{e_5})+1440\,\bigorb{e_4}\\
	&\quad +135\,(\bigorb{2\,e_1}+\bigorb{2\,e_6})+2160\,\bigorb{e_1+e_6}
	+2160\,(\bigorb{e_1+e_2}+\bigorb{e_2+e_6})\\
	&\quad +1080\,(\bigorb{e_1+e_5}+\bigorb{e_3+e_6}).
\end{align*}
\begin{align*}
	134217728\,\sigma_{27} &= 64988\,\bigorb{0} + 1232388\,(\bigorb{2\,e_1}+\bigorb{2\,e_6}) + 2745360\,\bigorb{2\,e_2} \\
	&\quad + 5714712\,(\bigorb{2\,e_3}+\bigorb{2\,e_5}) \\
	&\quad + 8916480\,\bigorb{2\,e_4} + 407700\,(\bigorb{4\,e_1}+\bigorb{4\,e_6}) \\
	&\quad + 6495120\,(\bigorb{2\,e_1+2\,e_2}+\bigorb{2\,e_2+2\,e_6}) \\
	&\quad + 2969136\,(\bigorb{2\,e_1+2\,e_3}+\bigorb{2\,e_5+2\,e_6}) + 5190480\,(\bigorb{2\,e_1+2\,e_4}+\bigorb{2\,e_4+2\,e_6}) \\
	&\quad + 9041760\,(\bigorb{2\,e_1+2\,e_5}+\bigorb{2\,e_3+2\,e_6}) + 5934600\,\bigorb{2\,e_1+2\,e_6} + 486864\,\bigorb{4\,e_2} \\
	&\quad + 4875120\,(\bigorb{2\,e_2+2\,e_3}+\bigorb{2\,e_2+2\,e_5}) + 1356480\,\bigorb{2\,e_2+2\,e_4} \\
	&\quad + 266544\,(\bigorb{4\,e_3}+\bigorb{4\,e_5}) \\
	&\quad + 617760\,(\bigorb{2\,e_3+2\,e_4}+\bigorb{2\,e_4+2\,e_5}) + 4155840\,\bigorb{2\,e_3+2\,e_5} + 10080\,\bigorb{4\,e_4} \\
	&\quad + 54945\,(\bigorb{6\,e_1}+\bigorb{6\,e_6}) \\
	&\quad + 1057104\,(\bigorb{4\,e_1+2\,e_2}+\bigorb{2\,e_2+4\,e_6}) + 282960\,(\bigorb{4\,e_1+2\,e_3}+\bigorb{2\,e_5+4\,e_6}) \\
	&\quad + 308880\,(\bigorb{4\,e_1+2\,e_4}+\bigorb{2\,e_4+4\,e_6}) + 1091880\,(\bigorb{4\,e_1+2\,e_5}+\bigorb{2\,e_3+4\,e_6}) \\
	&\quad + 1242000\,(\bigorb{4\,e_1+2\,e_6}+\bigorb{2\,e_1+4\,e_6}) + 509328\,(\bigorb{2\,e_1+4\,e_2}+\bigorb{4\,e_2+2\,e_6}) \\
	&\quad + 1034640\,(\bigorb{2\,e_1+2\,e_2+2\,e_3}+\bigorb{2\,e_2+2\,e_5+2\,e_6}) \\
	&\quad + 216000\,(\bigorb{2\,e_1+2\,e_2+2\,e_4}+\bigorb{2\,e_2+2\,e_4+2\,e_6}) \\
	&\quad + 2592000\,(\bigorb{2\,e_1+2\,e_2+2\,e_5}+\bigorb{2\,e_2+2\,e_3+2\,e_6}) + 7953120\,\bigorb{2\,e_1+2\,e_2+2\,e_6} \\
	&\quad + 26352\,(\bigorb{2\,e_1+4\,e_3}+\bigorb{4\,e_5+2\,e_6}) \\
	&\quad + 25920\,(\bigorb{2\,e_1+2\,e_3+2\,e_4}+\bigorb{2\,e_4+2\,e_5+2\,e_6}) \\
	&\quad + 583200\,(\bigorb{2\,e_1+2\,e_3+2\,e_5}+\bigorb{2\,e_3+2\,e_5+2\,e_6}) \\
	&\quad + 2693520\,(\bigorb{2\,e_1+2\,e_3+2\,e_6}+\bigorb{2\,e_1+2\,e_5+2\,e_6}) \\
	&\quad + 51840\,(\bigorb{2\,e_1+2\,e_4+2\,e_5}+\bigorb{2\,e_3+2\,e_4+2\,e_6}) + 1464480\,\bigorb{2\,e_1+2\,e_4+2\,e_6} \\
	&\quad + 110160\,(\bigorb{2\,e_1+4\,e_5}+\bigorb{4\,e_3+2\,e_6}) + 12384\,\bigorb{6\,e_2} \\
	&\quad + 115560\,(\bigorb{4\,e_2+2\,e_3}+\bigorb{4\,e_2+2\,e_5}) \\
	&\quad + 23760\,(\bigorb{2\,e_2+4\,e_3}+\bigorb{2\,e_2+4\,e_5}) + 246240\,\bigorb{2\,e_2+2\,e_3+2\,e_5} \\
	&\quad + 216\,(\bigorb{6\,e_3}+\bigorb{6\,e_5}) \\
	&\quad + 6480\,(\bigorb{4\,e_3+2\,e_5}+\bigorb{2\,e_3+4\,e_5}) + 2322\,(\bigorb{8\,e_1}+\bigorb{8\,e_6}) \\
	&\quad + 53136\,(\bigorb{6\,e_1+2\,e_2}+\bigorb{2\,e_2+6\,e_6}) \\
	&\quad + 6480\,(\bigorb{6\,e_1+2\,e_3}+\bigorb{2\,e_5+6\,e_6}) + 2160\,(\bigorb{6\,e_1+2\,e_4}+\bigorb{2\,e_4+6\,e_6}) \\
	&\quad + 33480\,(\bigorb{6\,e_1+2\,e_5}+\bigorb{2\,e_3+6\,e_6}) \\
	&\quad + 89370\,(\bigorb{6\,e_1+2\,e_6}+\bigorb{2\,e_1+6\,e_6}) + 22464\,(\bigorb{4\,e_1+4\,e_2}+\bigorb{4\,e_2+4\,e_6}) \\
	&\quad + 21600\,(\bigorb{4\,e_1+2\,e_2+2\,e_3}+\bigorb{2\,e_2+2\,e_5+4\,e_6}) \\
	&\quad + 73440\,(\bigorb{4\,e_1+2\,e_2+2\,e_5}+\bigorb{2\,e_2+2\,e_3+4\,e_6}) \\
	&\quad + 652320\,(\bigorb{4\,e_1+2\,e_2+2\,e_6}+\bigorb{2\,e_1+2\,e_2+4\,e_6}) \\
	&\quad + 4320\,(\bigorb{4\,e_1+2\,e_3+2\,e_5}+\bigorb{2\,e_3+2\,e_5+4\,e_6}) \\
	&\quad + 105840\,(\bigorb{4\,e_1+2\,e_3+2\,e_6}+\bigorb{2\,e_1+2\,e_5+4\,e_6}) \\
	&\quad + 19440\,(\bigorb{4\,e_1+2\,e_4+2\,e_6}+\bigorb{2\,e_1+2\,e_4+4\,e_6}) \\
	&\quad + 1080\,(\bigorb{4\,e_1+4\,e_5}+\bigorb{4\,e_3+4\,e_6}) \\
	&\quad + 131760\,(\bigorb{4\,e_1+2\,e_5+2\,e_6}+\bigorb{2\,e_1+2\,e_3+4\,e_6}) + 135000\,\bigorb{4\,e_1+4\,e_6} \\
	&\quad + 181440\,\bigorb{2\,e_1+4\,e_2+2\,e_6} \\
	&\quad + 190080\,(\bigorb{2\,e_1+2\,e_2+2\,e_3+2\,e_6}+\bigorb{2\,e_1+2\,e_2+2\,e_5+2\,e_6}) \\
	&\quad + 2160\,(\bigorb{2\,e_1+4\,e_3+2\,e_6}+\bigorb{2\,e_1+4\,e_5+2\,e_6}) + 17280\,\bigorb{2\,e_1+2\,e_3+2\,e_5+2\,e_6} \\
	&\quad + 27\,(\bigorb{10\,e_1}+\bigorb{10\,e_6}) \\
	&\quad + 432\,(\bigorb{8\,e_1+2\,e_2}+\bigorb{2\,e_2+8\,e_6}) + 1350\,(\bigorb{8\,e_1+2\,e_6}+\bigorb{2\,e_1+8\,e_6}) \\
	&\quad + 8640\,(\bigorb{6\,e_1+2\,e_2+2\,e_6}+\bigorb{2\,e_1+2\,e_2+6\,e_6}) \\
	&\quad + 2700\,(\bigorb{6\,e_1+4\,e_6}+\bigorb{4\,e_1+6\,e_6}) + 12960\,\bigorb{4\,e_1+2\,e_2+4\,e_6}.
\end{align*}
\endgroup
\end{proposition}
\begin{proof}
The coefficient of $t^i$ in the product is $2^i\sigma_i(b_1,\ldots,b_n)$.
The Weyl group permutes the opposite pairs, so the coefficient of $x^\alpha$ is constant on $\gva\alpha$.
The coefficient of $x^\alpha$ in $\bigorb{\alpha}$ is $1/\nops{\gva\alpha}$, which gives \Cref{eq_OrbitSums_E}.
For the displayed expansions, apply Newton's identities to the power sums of $y_a+y_a^{-1}$, and divide the elementary symmetric polynomial of degree $i$ by $2^i$.
The binomial theorem gives the power sums by collecting equal powers of the monomials in the two orbits, and \Cref{proposition_RecurrenceOrbitPolynomials} gives the products by averaging over the Weyl group.
Group each resulting exponent by its dominant representative using the simple reflections of \cite[Planche V]{bourbaki456}.
\end{proof}

\subsection{Hermite characterization with standard monomials}
\label{section_HermiteE6}

By \Cref{eq_OrbitSums_E,eq_cheby_poly}, we obtain $c_1,\ldots,c_n\in\Q[z_1,\ldots,z_r]$ by writing
\begin{equation}\label{eq_companion_coefficients_E}
	c_i(\orb{1},\ldots,\orb{r})
	=(-1)^i\,\sigma_i(b_1,\ldots,b_n)
	\qquad (1\leq i\leq n)
\end{equation}
in terms of the fundamental invariants. Thus $t^n+\sum_{i=1}^n c_i(\bigcos(x))\,t^{n-i}$ has roots $b_1(x),\ldots,b_n(x)$, by Vieta's formula.

Let $z\in\C^r$ with $\overline{z_i}=z_{\sigma(i)}$, where $\sigma$ is the permutation from \Cref{remark_PermutationOrb2}.
We can choose $x\in(\C^*)^r$ with $\bigcos(x)=z$, since $\Cx$ is integral over its invariant ring $\C[\orb{1},\ldots,\orb{r}]$.
For $x'=(\overline{x_1}^{-1},\ldots,\overline{x_r}^{-1})$, we have $\orb{i}(x')=\overline{\orb{\sigma(i)}(x)}=z_i$.
Since $b_a(x')=\overline{b_a(x)}$, the coefficients $c_i(z)$ are real by \Cref{eq_companion_coefficients_E}.
The point $(y_1(x),\ldots,y_n(x))$ solves system $\mathrm{(II)}$ with these coefficients.

The representatives $\lambda_a$ span the weight space, since their real span contains the orbit $\gva e_j$ and the reflection representation is irreducible.
They therefore generate a sublattice of finite index in $\Weights$.
Consequently $x\in\TTorus^r$ if and only if all $y_a(x)$ have modulus $1$.
By \Cref{Corollary_SolutionsSystemII}, this gives the Hermite criterion for $z\in\Image$.

For $\RootE[6]$, the permutation $\sigma$ interchanges $1$ with $6$ and $3$ with $5$, and fixes $2$ and $4$.
In the real coordinates of \cite[Eq.~(3.8)]{torbits24}, we therefore substitute
\begin{equation}\label{eq_real_coords_E6}
\begin{aligned}
	z_1&=\widehat z_1+\mathrm{i}\widehat z_6, & z_6&=\widehat z_1-\mathrm{i}\widehat z_6,\\
	z_3&=\widehat z_3+\mathrm{i}\widehat z_5, & z_5&=\widehat z_3-\mathrm{i}\widehat z_5,
	& z_2&=\widehat z_2,\quad z_4=\widehat z_4 .
\end{aligned}
\end{equation}
The substituted $c_i$ belong to $\Q[\widehat z]$, since they are real on $\R^6$ and have coefficients in $\Q[\mathrm{i}]$.
\begin{theorem}
\label{HermiteCharacterizationE6}
Take $r=6$, $j=1$ and $n=27$ in \Cref{eq_OrbitSums_E,eq_companion_coefficients_E}.
Let $C(\widehat z)$ be the companion matrix of $t^{27}+\sum_{k=1}^{27}c_k(z)t^{27-k}$ after the substitution \emph{\Cref{eq_real_coords_E6}} and set
\[
	H(\widehat z)_{ij}:=\trace(C(\widehat z)^{i+j-2}-C(\widehat z)^{i+j})
	\qquad(1\leq i,j\leq27).
\]
Then $\rImage=\{\widehat z\in\R^6\,\vert\,H(\widehat z)\succeq0\}$.
\end{theorem}

%% file: section_E7.tex
\section{Type \texorpdfstring{\RootE[7]}{E7}}
\label{section_proofE7}
\setcounter{equation}{0}

\subsection{Orbit polynomials}

By \cite[Planche VI]{bourbaki456}, the stabilizer of $\fweight{7}$ is the
Weyl group of type $\RootE[6]$, generated by the first six simple reflections.
The index of this subgroup is $2903040/51840=56$.
The Dynkin diagram has no nontrivial automorphism, so the opposition involution $-w_0$ is the identity.
Hence $-\mathrm{Id}\in\weyl$ and the orbit $\weyl\,\fweight{7}$ consists of $28$ opposite
pairs. Choose one weight from each pair and denote the corresponding monomials by $y_1,\ldots,y_{28}$.
Set $b_a=(y_a+y_a^{-1})/2$ for $1\leq a\leq28$.

For $1\leq i\leq 28$, let $\sigma_i$ be the $i$--th elementary symmetric function evaluated at $b_1,\ldots,b_{28}$.

\begin{proposition}
\label{OrbitSumsE7}
In $\Cx$, the elementary symmetric functions have the following orbit expansions.
\begingroup
\allowdisplaybreaks[1]
\begin{align*}
	\sigma_{1} &= 28\,\bigorb{e_7} .
\end{align*}
\begin{align*}
	\sigma_{2} &= 189\,\bigorb{e_6} + 189\,\bigorb{e_1} .
\end{align*}
\begin{align*}
	\sigma_{3} &= 315\,\bigorb{e_7} + 504\,\bigorb{e_5} + 1512\,\bigorb{e_2} + 945\,\bigorb{e_1+e_7} .
\end{align*}
\begin{align*}
	33554432\,\sigma_{28} &= 5742\,\bigorb{0} + 7\,\bigorb{10\,e_7} + 219576\,\bigorb{2\,e_7} + 66360\,\bigorb{4\,e_7} + 7875\,\bigorb{6\,e_7} + 322\,\bigorb{8\,e_7} + 1531656\,\bigorb{2\,e_6} \\
	&\quad + 652050\,\bigorb{2\,e_6+2\,e_7} + 48195\,\bigorb{2\,e_6+4\,e_7} + 945\,\bigorb{2\,e_6+6\,e_7} + 39690\,\bigorb{4\,e_6} \\
	&\quad + 1890\,\bigorb{4\,e_6+2\,e_7} + 3063816\,\bigorb{2\,e_5} + 1256472\,\bigorb{2\,e_5+2\,e_7} + 45360\,\bigorb{2\,e_5+4\,e_7} \\
	&\quad + 77112\,\bigorb{2\,e_5+2\,e_6} + 504\,\bigorb{4\,e_5} + 1935360\,\bigorb{2\,e_4} + 569520\,\bigorb{2\,e_4+2\,e_7} + 5040\,\bigorb{2\,e_4+4\,e_7} \\
	&\quad + 15120\,\bigorb{2\,e_4+2\,e_6} + 2346120\,\bigorb{2\,e_3} + 2754864\,\bigorb{2\,e_3+2\,e_7} + 163296\,\bigorb{2\,e_3+4\,e_7} \\
	&\quad + 1512\,\bigorb{2\,e_3+6\,e_7} + 733320\,\bigorb{2\,e_3+2\,e_6} + 22680\,\bigorb{2\,e_3+2\,e_6+2\,e_7} + 35280\,\bigorb{2\,e_3+2\,e_5} \\
	&\quad + 3024\,\bigorb{4\,e_3} + 1333800\,\bigorb{2\,e_2} + 2661120\,\bigorb{2\,e_2+2\,e_7} + 272160\,\bigorb{2\,e_2+4\,e_7} \\
	&\quad + 7560\,\bigorb{2\,e_2+6\,e_7} + 1443960\,\bigorb{2\,e_2+2\,e_6} + 136080\,\bigorb{2\,e_2+2\,e_6+2\,e_7} + 226800\,\bigorb{2\,e_2+2\,e_5} \\
	&\quad + 7560\,\bigorb{2\,e_2+2\,e_5+2\,e_7} + 7560\,\bigorb{2\,e_2+2\,e_4} + 344736\,\bigorb{2\,e_2+2\,e_3} + 45360\,\bigorb{2\,e_2+2\,e_3+2\,e_7} \\
	&\quad + 57672\,\bigorb{4\,e_2} + 25704\,\bigorb{4\,e_2+2\,e_7} + 1512\,\bigorb{4\,e_2+2\,e_6} + 72\,\bigorb{6\,e_2} + 433755\,\bigorb{2\,e_1} \\
	&\quad + 2029860\,\bigorb{2\,e_1+2\,e_7} + 309960\,\bigorb{2\,e_1+4\,e_7} + 15309\,\bigorb{2\,e_1+6\,e_7} + 189\,\bigorb{2\,e_1+8\,e_7} \\
	&\quad + 2723490\,\bigorb{2\,e_1+2\,e_6} + 472500\,\bigorb{2\,e_1+2\,e_6+2\,e_7} + 7560\,\bigorb{2\,e_1+2\,e_6+4\,e_7} \\
	&\quad + 5670\,\bigorb{2\,e_1+4\,e_6} + 1179360\,\bigorb{2\,e_1+2\,e_5} + 120960\,\bigorb{2\,e_1+2\,e_5+2\,e_7} + 128520\,\bigorb{2\,e_1+2\,e_4} \\
	&\quad + 384048\,\bigorb{2\,e_1+2\,e_3} + 127008\,\bigorb{2\,e_1+2\,e_3+2\,e_7} + 1678320\,\bigorb{2\,e_1+2\,e_2} \\
	&\quad + 1209600\,\bigorb{2\,e_1+2\,e_2+2\,e_7} + 30240\,\bigorb{2\,e_1+2\,e_2+4\,e_7} + 143640\,\bigorb{2\,e_1+2\,e_2+2\,e_6} \\
	&\quad + 8064\,\bigorb{2\,e_1+4\,e_2} + 81270\,\bigorb{4\,e_1} + 170100\,\bigorb{4\,e_1+2\,e_7} + 7560\,\bigorb{4\,e_1+4\,e_7} \\
	&\quad + 68040\,\bigorb{4\,e_1+2\,e_6} + 42840\,\bigorb{4\,e_1+2\,e_2} + 2205\,\bigorb{6\,e_1} .
\end{align*}
\endgroup
\end{proposition}
\begin{proof}
For the $28$ opposite pairs in $\gva e_7$, let $b_a$ be as above and set $P_k=\sum_a(2b_a)^k$.
By the binomial theorem and $-\mathrm{Id}\in\weyl$, we have
\[
\quad P_k=28\sum_{j=0}^k\binom{k}{j}\,\bigorb{(k-2j)e_7}.
\]
Newton's identities give $i\,2^i\sigma_i=\sum_{k=1}^i(-1)^{k-1}2^{i-k}\sigma_{i-k}P_k$, with $\sigma_0=1$.
Starting with $e_7$, applying the simple reflections of \cite[Planche VI]{bourbaki456} gives its $56$ orbit weights.
At each multiplication in the recurrence, multiply two orbit polynomials by fixing the first weight, adding each vector in the second orbit, and averaging the orbit polynomials indexed by these sums.
Replacing each sum by its dominant representative gives the displayed equations.
\end{proof}

\subsection{Hermite characterization with standard monomials}

By \Cref{OrbitSumsE7,eq_cheby_poly}, the coefficients $c_1,\ldots,c_{28}$ are given by \Cref{eq_companion_coefficients_E} with $r=j=7$ and $n=28$.
Since $-\mathrm{Id}\in\weyl$, the permutation $\sigma$ is the identity and the argument of \Cref{section_HermiteE6} applies with $z\in\R^{7}$.

\begin{theorem}
\label{HermiteCharacterizationE7}
Let $C(z)$ be the companion matrix of
$t^{28}+c_1(z)t^{27}+\ldots+c_{28}(z)$ and define
$H\in\QX^{28\times28}$ by
\[
	H(z)_{ij}=\trace(C(z)^{i+j-2}-C(z)^{i+j})
	\qquad(1\leq i,j\leq28).
\]
Then $\Image=\rImage=\{z\in\R^7\,\vert\,H(z)\succeq0\}$.
\end{theorem}

%% file: section_E8.tex
\section{Type \texorpdfstring{\RootE[8]}{E8}}
\label{section_proofE8}
\setcounter{equation}{0}

\subsection{Orbit polynomials}

By \cite[Planche VII]{bourbaki456}, the highest root is $\fweight{8}$.
Its orbit consists of all $240$ roots, and its stabilizer is the Weyl group
of type $\RootE[7]$ generated by the first seven simple reflections.
The Dynkin diagram has no nontrivial automorphism, so the opposition involution $-w_0$ is the identity and $-\mathrm{Id}\in\weyl$.
Choose one root from each of the $120$ opposite pairs and denote the
corresponding monomials by $y_1,\ldots,y_{120}$.
Set $b_a=(y_a+y_a^{-1})/2$ for $1\leq a\leq120$.

For $1\leq i\leq 120$, let $\sigma_i$ be the $i$--th elementary symmetric function evaluated at $b_1,\ldots,b_{120}$.

\begin{proposition}
\label{OrbitSumsE8}
The orbit expansion of $\sigma_i$ for $1\leq i\leq 120$ is given by \Cref{eq_OrbitSums_E} with $r=j=8$ and $n=120$.
In particular, we have
\begin{align*}
\sigma_1 &= 120\,\bigorb{e_8},\\
\sigma_2 &= 3780\,\bigorb{e_1}+1680\,(\bigorb{e_7}+\bigorb{e_8}),\\
\sigma_3 &= 280\,\bigorb{0}+22680\,\bigorb{e_8}+83160\,\bigorb{e_7}
	+7560\,\bigorb{e_6}+60480\,\bigorb{e_2}+83160\,\bigorb{e_1}\\
	&\quad +840\,\bigorb{2\,e_8}+22680\,\bigorb{e_1+e_8}.
\end{align*}
\end{proposition}
\begin{proof}
Apply \Cref{OrbitSumsE6} to the opposite pairs in $\gva e_8$, using the simple reflections of \cite[Planche VII]{bourbaki456} for the first three coefficients.
\end{proof}

\subsection{Hermite characterization with standard monomials}

By \Cref{OrbitSumsE8,eq_cheby_poly}, the coefficients $c_1,\ldots,c_{120}$ are given by \Cref{eq_companion_coefficients_E} with $r=j=8$ and $n=120$.
Since $-\mathrm{Id}\in\weyl$, the permutation $\sigma$ is the identity and the argument of \Cref{section_HermiteE6} applies with $z\in\R^{8}$.

\begin{theorem}
\label{HermiteCharacterizationE8}
Let $C(z)$ be the companion matrix of
$t^{120}+c_1(z)t^{119}+\ldots+c_{120}(z)$ and define
$H\in\QX^{120\times120}$ by
\[
	H(z)_{ij}=\trace(C(z)^{i+j-2}-C(z)^{i+j})
	\qquad(1\leq i,j\leq120).
\]
Then $\Image=\rImage=\{z\in\R^8\,\vert\,H(z)\succeq0\}$.
\end{theorem}

%% file: section9_MainProof.tex
\section{Unified description with Chebyshev polynomials}
\label{section_proofMain}
\setcounter{equation}{0}

Finally, we extend \cite[Thm.~10.1]{torbits24} to $\RootF[4]$, $\RootE[6]$, $\RootE[7]$ and $\RootE[8]$.
We use the real generalized Chebyshev polynomials from \cite[Prop.~3.8]{torbits24}.
Let $r$ be the rank of $\Roots$, $m$ the size of the Hermite matrix and $\fweight{d}$ the fundamental weight used in its construction.
\Cref{tab_OrbitParameters} gives $m$ and $\fweight{d}$ for each type.
Here $e_d$ is the coordinate vector of $\fweight{d}$ in the fundamental weight basis.
In particular, $\TT_{k e_d}$ denotes the real part of $T_{k e_d}$ in the real coordinates $\widehat{z}$ and $\TT_0=1$.
For $\RootE[6]$, it is given by $(T_{k e_1}+T_{k e_6})/2$ after the change of coordinates in \cite[Eq.~(3.8)]{torbits24}.

\begin{theorem}\label{MainThm}
Let $H \in \Q[\widehat{z}]^{m\times m}$ be the matrix polynomial with entries
\begin{align*}
	H_{ij}
=&	- \TT_{(i+j)\,e_d} + \sum\limits_{\ell=1}^{\lceil (i+j)/2 \rceil -1}
	\left(4\binom{i+j-2}{\ell-1}-\binom{i+j}{\ell}\right)\TT_{(i+j-2\ell)\,e_d}\\
&+	\frac{1}{2}\begin{cases}
	4\binom{i+j-2}{(i+j)/2-1}-\binom{i+j}{(i+j)/2}, & \tbox{if $i+j$ is even},\\
	0, & \tbox{if $i+j$ is odd}.
	\end{cases}
\end{align*}
Then the real $\TTorus$--orbit space of the multiplicative action of $\weyl$ on $\TTorus^r$ is
$\rImage=\{\widehat{z}\in\R^r\,\vert\,H(\widehat{z})\succeq 0\}$.
\end{theorem}

The following two lemmata extend the orbit average and trace formulae of \cite[Lems.~10.2 \& 10.3]{torbits24} to the directions $e_d$ listed above.

\begin{lemma}\label{lemma_OrbitMain}
Let $y_1,\ldots,y_m$ be the monomials in the Hermite construction of the respective type.
For every $k\geq 0$, we have
\[
	\frac{1}{m}\sum_{a=1}^m \bigl(y_a^k+y_a^{-k}\bigr)
=	\bigorb{k e_d}+\bigorb{-k e_d}.
\]
\end{lemma}
\begin{proof}
For $\RootA$ and $\RootE[6]$, take the $y_a$ to be the distinct monomials in $\gva\cdot x_d$; interchanging $y_a$ and $y_a^{-1}$ leaves the sum unchanged. Thus the averages of the $y_a^k$ and of the $y_a^{-k}$ are $\bigorb{k e_d}$ and $\bigorb{-k e_d}$, respectively. This also applies to $\RootA[1]$, where $y_2=y_1^{-1}$.
In the remaining types, $\gva\cdot x_d$ consists of $m$ opposite pairs of monomials $y_a,y_a^{-1}$, and $\bigorb{k e_d}=\bigorb{-k e_d}$ is their average after raising each monomial to the $k$--th power.
\end{proof}

\begin{lemma}\label{lemma_OrbitMain2}
Let $x\in\TTorus^r$ and $\widehat{z}=\rbigcos(x)$. Let $C$ be an $m\times m$ matrix whose eigenvalues, counted with multiplicities, are $(y_a(x)+y_a(x)^{-1})/2$ for $1\leq a\leq m$. For every $k\geq 0$, we have
\[
	\trace(C^k)=\frac{m}{2^k}\sum_{\ell=0}^k \binom{k}{\ell}
	\TT_{|k-2\ell|e_d}(\widehat{z}).
\]
\end{lemma}
\begin{proof}
The trace of $C^k$ is the sum of the $k$--th powers of its eigenvalues. Expand these powers by the binomial theorem and use $\binom{k}{\ell}=\binom{k}{k-\ell}$ to obtain
\[
	\trace(C^k)
=	\frac{1}{2^{k+1}}\sum_{\ell=0}^{k}\binom{k}{\ell}
	\sum_{a=1}^m\bigl(y_a(x)^{k-2\ell}+y_a(x)^{2\ell-k}\bigr).
\]
By \Cref{lemma_OrbitMain}, the inner sum is $m(\bigorb{(k-2\ell)e_d}(x)+\bigorb{(2\ell-k)e_d}(x))$, which equals $2m\,\TT_{|k-2\ell|e_d}(\widehat{z})$.
\end{proof}

\begin{proof}[Proof of \emph{\Cref{MainThm}}]
For $\RootA$, $\RootC$, $\RootB$, $\RootD$ and $\RootG[2]$, take the matrix $K$ in the standard monomial basis from
\cite[Thms.~5.3, 6.3, 7.4, 8.4 \& 9.3]{torbits24}, respectively; for the remaining types take $K$ from
\Cref{HermiteCharacterizationF4,HermiteCharacterizationE6,HermiteCharacterizationE7,HermiteCharacterizationE8}.
Express $K$ in the real coordinates $\widehat{z}$.
For $\RootA[1]$, both nodes are $\widehat z_1$; in that case take
$K=(2(1-\widehat z_1^2)\widehat z_1^{\,i+j-2})_{1\leq i,j\leq2}$, which is positive semi--definite exactly on $[-1,1]$.
Thus $\rImage=\{\widehat{z}\in\R^r\,\vert\,K(\widehat{z})\succeq 0\}$.
For $x\in\TTorus^r$ and $\widehat{z}=\rbigcos(x)$, its entries are
$K_{ij}(\widehat{z})=\trace(C^{i+j-2})-\trace(C^{i+j})$, where $C$ has the eigenvalues in \Cref{lemma_OrbitMain2}.
Set $k=i+j$. In the difference of the two trace formulae, the terms indexed by $\ell$ and $k-\ell$ in the second trace coincide; the middle term $\ell=k/2$ occurs only once when $k$ is even. The same holds for the first trace with $k-2$ in place of $k$.
Collecting terms gives
\[
	K_{ij}(\widehat{z})=\frac{2m}{2^{i+j}}H_{ij}(\widehat{z}).
\]
This identity holds as a polynomial identity in $\widehat{z}$. Indeed, a Laurent polynomial vanishing on $\TTorus^r$ is zero, by applying the univariate root bound successively to its variables. The coordinates of $\rbigcos$ are algebraically independent, since they are obtained from the fundamental orbit polynomials by an invertible complex linear change of coordinates.
Hence $H=D K D$ with $D_{ii}=2^i/\sqrt{2m}$ and $D_{ij}=0$ for $i\neq j$. The matrices $H(\widehat{z})$ and $K(\widehat{z})$ are positive semi--definite at the same points.
\end{proof}

\begin{remark}\label{remark_mainthm}
The matrix polynomial $H\in\Q[\widehat{z}]^{m\times m}$ from \emph{\Cref{MainThm}} follows the pattern
\begin{tiny}
\[
\begin{bmatrix}
	{\TT_{0}-\TT_{2\,e_d}}& 
	{\TT_{e_d} -\TT_{3\,e_d}}& 
	{\TT_{0}- \TT_{4\,e_d}}&
	{2\TT_{e_d}- \TT_{3\,e_d} - \TT_{5\,e_d}}&
	\cdots\\
	
	{\TT_{e_d} -\TT_{3\,e_d}}& 
	{\TT_{0}- \TT_{4\,e_d}}&
	{2 \TT_{e_d}- \TT_{3\,e_d} - \TT_{5\,e_d}}&
	{2 \TT_{0} +  \TT_{2\,e_d}-2 \TT_{4\,e_d} -  \TT_{6\,e_d}}&
	\cdots\\
	
	{\TT_{0}- \TT_{4\,e_d}}& 
	{2\TT_{e_d}- \TT_{3\,e_d} - \TT_{5\,e_d}}& 
	{2 \TT_{0} +  \TT_{2\,e_d}-2 \TT_{4\,e_d} -  \TT_{6\,e_d}}&
	{5 \TT_{e_d} - \TT_{3\,e_d} - 3 \TT_{5\,e_d} - \TT_{7\,e_d}}&
	\cdots\\
	
	{2\TT_{e_d}- \TT_{3\,e_d} - \TT_{5\,e_d}}&
	{2 \TT_{0} +  \TT_{2\,e_d}-2 \TT_{4\,e_d} -  \TT_{6\,e_d}}&
	{5 \TT_{e_d} - \TT_{3\,e_d} - 3 \TT_{5\,e_d} - \TT_{7\,e_d}}&
	{5 \TT_{0} + 4 \TT_{2\,e_d} - 4 \TT_{4\,e_d} - 4 \TT_{6\,e_d} - \TT_{8\,e_d}}&
	\cdots\\
	
	\vdots & \vdots & \vdots & \vdots & \ddots
\end{bmatrix}.
\]
\end{tiny}
\begin{enumerate}
\item The only $\TT_\alpha$ occurring in $H$ are those, where $\alpha\in\N^r$ is a multiple of $e_d$. 
An entry is a linear combination of at most $m+1$ such polynomials. 
The largest index occurring on this ray is $2m$, in the entry $H_{mm}$. 
\item $H$ has Hankel structure, that is, $H_{ij}=H_{k\ell}$ whenever $i+j=k+\ell$. 
Therefore, the number of distinct entries is at most  $2\,m-1$. 
\item For $k\leq m$, the leading $k\times k$ principal submatrix is given by the same entry formula with $1\leq i,j\leq k$.
\end{enumerate} 
\end{remark}

%% file: section9_voronoi.tex
% !TEX root = Hermite.tex

\section{The spectral bound for $\RootE[8]$}
\label{section_voronoi}
\setcounter{equation}{0}

Let $\Corootlattice$ be a full--dimensional lattice in a Euclidean space $V$.
Its Vorono\"i cell is
\[
	\operatorname{Vor}(\Corootlattice)
=	\{u\in V\,\vert\,\forall\lambda\in\Corootlattice:\,\|u\|\leq\|u-\lambda\|\}.
\]
A nonzero vector $\lambda\in\Corootlattice$ is a \textbf{strict Vorono\"i vector} if
$\operatorname{Vor}(\Corootlattice)$ and $\lambda+\operatorname{Vor}(\Corootlattice)$ share a facet.
Let $S$ be the set of strict Vorono\"i vectors.
The \textbf{chromatic number} $\chi(\Corootlattice)$ is the chromatic number of the graph with vertex set $\Corootlattice$, in which $\lambda$ and $\lambda'$ are adjacent if $\lambda-\lambda'\in S$.
Thus, $\chi(\Corootlattice)$ is the least number of colors needed to color the translates of the Vorono\"i cell so that cells sharing a facet receive different colors.

\begin{proposition}
\label{proposition_voronoi_coroot}
\cite[\S4.2]{chromatic22}
Let $\Roots$ be an irreducible crystallographic root system with highest root $\rho_0$.
The strict Vorono\"i vectors of the coroot lattice $\Corootlattice=Q^\vee(\Roots)$ form the orbit $\weyl\rho_0^\vee$.
\end{proposition}
\begin{proof}
The lattice $Q^\vee(\Roots)$ is generated by the root system $\Roots^\vee$.
The strict Vorono\"i vectors of an irreducible root lattice are the short roots of its root system, see \cite[Ch.~21, Thm.~8]{conway1988a}.
Since $\rho_0$ is a long root of $\Roots$, its coroot $\rho_0^\vee$ is a short root of $\Roots^\vee$.
The Weyl groups of $\Roots$ and $\Roots^\vee$ are equal, and act transitively on the roots of each length.
\end{proof}

Let $\Corootlattice=Q^\vee(\Roots)$ and $S=\weyl\rho_0^\vee$ as above.
By \cite[\S4.1]{chromatic22}, the spectral bound is
\begin{equation}\label{eq_voronoi_spectral_bound}
	\chi(\Corootlattice)\geq 1-\frac{1}{F},
	\qquad
	F=\min_{u\in V}\frac{1}{\nops{S}}\sum_{\lambda\in S}\mexp{\lambda,u}.
\end{equation}
Indeed, one may average any probability measure on $S$ over $\weyl$ without decreasing the minimum of its Fourier transform.
There is only one orbit in $S$, so the resulting measure is uniform.
If $\rho_0^\vee\in\Weights$, then the objective in \Cref{eq_voronoi_spectral_bound} is the orbit polynomial associated to $\rho_0^\vee$.
Otherwise, we may take a positive multiple $\mu\in\Weights$ of $\rho_0^\vee$, since scaling all the frequencies amounts to scaling $u$ in $V$.
We identify $\mu$ with its coordinates in the fundamental weight basis.
In either case, if $\mu$ denotes the chosen weight, then by \Cref{eq_cheby_poly,MainThm},
\begin{equation}\label{eq_voronoi_hermite_bound}
	F=\min_{\widehat z\in\rImage}\TT_\mu(\widehat z)
	=\min\{\TT_\mu(\widehat z)\,\vert\,H(\widehat z)\succeq0\}.
\end{equation}

\begin{theorem}\label{theorem_voronoi_E8}
For a root system $\Roots$ of type $\RootE[8]$, the spectral bound is sharp for $\chi(Q^\vee(\Roots))=16$.
\end{theorem}
\begin{proof}
We normalize the roots to have squared length $2$.
Then $\rho_0^\vee=\rho_0=\fweight{8}$, and $S$ is the set of all $240$ roots.
Since $-\mathrm{Id}\in\weyl$, we have $\rImage=\Image$, and the objective of \Cref{eq_voronoi_hermite_bound} is $T_{e_8}(z)=z_8$.
By \Cref{MainThm}, we may write a minimizer as $z=\bigcos(x)$ for $x\in\TTorus^8$, with $x$ represented by $u\in V$ as in \Cref{subsec_NonlinearActions}.
In particular,
\begin{equation}\label{eq_voronoi_E8_root_sum}
	240\,z_8=S(u):=\sum_{\alpha\in\Roots}\mexp{\alpha,u}.
\end{equation}
We use the following realization from \cite[Planche VII]{bourbaki456}, where $\varepsilon_1,\ldots,\varepsilon_8$ are the coordinate vectors of $\R^8$:
\[
	\Roots
=	\{\pm\varepsilon_i\pm\varepsilon_j\,\vert\,1\leq i<j\leq8\}
	\cup\left\{\frac12\sum_{i=1}^8\delta_i\varepsilon_i\,\middle|\,
	\delta_i\in\{-1,1\},\ \prod_{i=1}^8\delta_i=1\right\}.
\]

We first restrict a minimizer to a subspace of dimension four, following the reduction in \cite[Appendix~B.3]{DMMV}.
For a root subsystem, the Jacobian of its fundamental invariants in torus coordinates is a nonzero constant times its Weyl denominator.
Indeed, the determinant of the logarithmic derivatives is alternating and has highest exponent $\sum_i\fweight{i}$ with nonzero coefficient, so the Weyl denominator formula gives this identity.
Consequently, the differentials of the fundamental invariants are independent at a point where no root monomial is $1$.
If a restriction of $S$ is a nonconstant affine combination of the fundamental invariants of a factor, its differential in that factor can vanish only where a root monomial is $1$.

Consider the roots
\[
	\beta_1=\varepsilon_7+\varepsilon_8,\qquad
	\beta_2=\varepsilon_7-\varepsilon_8,\qquad
	\beta_3=\varepsilon_5+\varepsilon_6,\qquad
	\beta_4=\varepsilon_3+\varepsilon_4.
\]
The successive subsystems perpendicular to the preceding roots have types $\RootE[8]$, $\RootE[7]$, $\RootD[6]$, and $\RootD[4]\times\RootA[1]$.
The restrictions of $S$ are as follows, with $\orb{i}$ denoting the fundamental invariants of the stated subsystem, evaluated at the corresponding torus point. In the last line, $d=2\cos(2\pi u_5)$ is the character of the $\RootA[1]$ factor.
\begin{align*}
	\left.S\right|_{\RootE[8]}&=240\,\orb{8},\\
	\left.S\right|_{\RootE[7]}&=126\,\orb{1}+112\,\orb{7}+2,\\
	\left.S\right|_{\RootD[6]}&=60\,\orb{2}+48\,\orb{1}+64\,(\orb{5}+\orb{6})+4,\\
	\left.S\right|_{\RootD[4]\times\RootA[1]}&=24\,\orb{2}+16(d+2)(\orb{1}+\orb{3}+\orb{4})+d^2+8d+4.
\end{align*}
These are the branching formulas of \cite[Appendix~B.3]{DMMV} written in orbit polynomials. For example, on $\RootD[6]$ the integral roots in the first six coordinates contribute $60\,\orb{2}$, the mixed integral roots contribute $48\,\orb{1}$, and the four integral roots in the last two coordinates contribute $4$.
The half--integral roots project to the two half--spin orbits, each with multiplicity two, giving $64\,(\orb{5}+\orb{6})$.

In each line, the coefficient of the highest--root fundamental invariant of the factor under consideration is nonzero. In the last line we hold $d$ fixed and use the $\RootD[4]$ factor.
Thus, at a minimizer, a root monomial of that factor equals $1$.
By Weyl conjugacy within the factor, we can take this root to be $\beta_i$ at the $i$--th step, without changing the preceding pairings.
The condition $\sprod{\beta_i,u}\in\Z$ can then be replaced by $\sprod{\beta_i,u}=0$ by subtracting a period.
In fact, the vectors
\[
	\varepsilon_6+\varepsilon_7,\qquad
	\frac12(-1,1,1,1,1,1,1,-1),\qquad
	\varepsilon_4+\varepsilon_5,\qquad
	\varepsilon_2+\varepsilon_3
\]
belong to $Q^\vee(\Roots)$, and the $i$--th vector pairs to $1$ with $\beta_i$ and to $0$ with all preceding roots.
We conclude that a minimizer can be represented by
\[
	u=(a+b,a-b,c,-c,s,-s,0,0).
\]

Set $t_j=2\cos(2\pi v_j)$ for $(v_1,v_2,v_3,v_4)=(a,b,c,s)$.
For the four remaining orthogonal roots
$\varepsilon_1+\varepsilon_2$, $\varepsilon_1-\varepsilon_2$, $\varepsilon_3-\varepsilon_4$, and $\varepsilon_5-\varepsilon_6$,
we have $t_j^2=2(1+b_j)$, where $b_j$ here denotes the corresponding root cosine.
The interval conditions from the Hermite form give $b_j\in[-1,1]$, hence $t_j\in[-2,2]$.
Group the coordinates into the pairs $12$, $34$, $56$, and $78$.
The integral roots within pairs contribute $\sum_{j=1}^4 t_j^2$, and the integral roots across pairs contribute $\sum_{i<j} B_iB_j$, with $B=(t_1t_2,2t_3,2t_4,4)$.
For each sign choice in the first six coordinates of a half--integral root, there are two admissible choices in the last two coordinates, both with trivial phase there.
The half--integral roots therefore contribute $2(t_1+t_2)(t_3+2)(t_4+2)$.
Adding these contributions gives
\begin{equation}\label{eq_voronoi_E8_four_variables}
	S(u)+16=\sum_{j=1}^4 t_j^2-\prod_{j=1}^4t_j+\prod_{j=1}^4(t_j+2).
\end{equation}
For $t\in[-2,2]^4$, the last product is nonnegative. Furthermore,
\[
	\sum_{j=1}^4t_j^2\geq 4\sqrt{\left|\prod_{j=1}^4t_j\right|}
	\geq\left|\prod_{j=1}^4t_j\right|,
\]
where the first inequality is the arithmetic--geometric mean inequality and the second follows from $\left|\prod_jt_j\right|\leq16$.
Thus $S\geq-16$ at a global minimizer. Equality is attained at $u=\varepsilon_1$, where the integral roots contribute $112$ and the half--integral roots contribute $-128$.
By \Cref{eq_voronoi_E8_root_sum,eq_voronoi_spectral_bound}, we obtain
\[
	F=-\frac{16}{240}=-\frac{1}{15},\qquad
	\chi(Q^\vee(\Roots))\geq 16.
\]

For the matching upper bound, use the decomposition $Q^\vee(\Roots)=Q(\RootD[8])\cup(h+Q(\RootD[8]))$, where $h=(1/2,\ldots,1/2)$ and $Q(\RootD[8])$ is the lattice of integral vectors with even coordinate sum.
As in \cite[Section~6]{DMMV}, we color each coset with eight colors.
More explicitly, label the coordinate positions by the eight distinct vectors $a_i\in\mathbb{F}_2^3$.
For $y\in Q(\RootD[8])$ and $\epsilon\in\{0,1\}$, assign to $y+\epsilon h$ the color
\[
	\left(\epsilon,\ \sum_{i=1}^8(y_i\bmod 2)a_i\right).
\]
A half--integral root step changes the first component, while an integral root step $\pm\varepsilon_i\pm\varepsilon_j$ keeps the first component and adds $a_i+a_j\neq 0$ to the second.
This is a proper $16$--coloring, completing the proof.
\end{proof}